\documentclass[twoside]{article}
\usepackage{amsmath,amssymb,amscd,amsthm,verbatim,alltt,amsfonts,array}
\usepackage{mathrsfs}
\usepackage[english]{babel}
\usepackage{latexsym}
\usepackage{amssymb}
\usepackage{euscript}
\usepackage{graphicx}
\usepackage{color}
\usepackage{booktabs,longtable}
\usepackage[colorlinks,plainpages,citecolor=blue]{hyperref}

\usepackage{caption}

\theoremstyle{plain}
\newtheorem{thm}{Theorem}[section]
\newtheorem{cor}[thm]{Corollary}
\newtheorem{lem}[thm]{Lemma}
\newtheorem{prop}[thm]{Proposition}

\newtheorem{rem}[thm]{\bf{Remark}}
\newtheorem{exa}[thm]{Example}
\numberwithin{equation}{section}

\DeclareMathOperator{\Soc}{Soc}
\DeclareMathOperator{\Aut}{Aut}
\DeclareMathOperator{\Out}{Out}
\DeclareMathOperator{\Inn}{Inn}
\DeclareMathOperator{\Irr}{Irr}
\DeclareMathOperator{\Dih}{Dih}
\DeclareMathOperator{\rad}{rad}
\newcommand{\hm}{\operatorname{hm}}
\newcommand{\PSL}{\mathrm{PSL}}
\newcommand{\PGL}{\mathrm{PGL}}
\newcommand{\PSU}{\mathrm{PSU}}
\newcommand{\PGaL}{\mathrm{P\Gamma L}}
\newcommand{\triv}{\{1\}}

\providecommand{\adresa}[1]{\par\bigskip\noindent{\footnotesize #1}\par}

\begin{document}

\begin{center} {\bf NONSOLVEABLE GROUPS AND THE HARMONIC MEAN OF ELEMENT ORDERS }\\
          {by}\\
{\sc  Khawar Mehmood }
\end{center}

\begin{abstract}
Let $G$ be a finite group, $m(G)=\sum_{x\in G}1/o(x)$ and $\hm(G)=|G|/m(G)$ the harmonic mean of the element orders of $G$.
Ple\c{s}ca and T\u{a}rn\u{a}uceanu (2026) asked whether $\hm(G)<\hm(A_5)=1800/599$ implies that $G$ is solvable, and Khalili Asboei (2026) proved this for $\hm(G)\le 30/11$.
We prove that every nonsolvable finite group satisfies $\hm(G)\ge 1800/599$, with equality if and only if $G\cong A_5$, and that every other nonsolvable group satisfies $\hm(G)\ge 600/179=\hm(S_5)$, with equality if and only if $G\cong S_5$.
The proof uses the class number bound of Fulman and Guralnick (2012), a theorem of Laffey (1976) and a bound of Burness and Scott (2009).
We also show that a solvable group of order divisible by $15$ with $\hm(G)\le 40/13$ is isomorphic to $D_{30}$ or $D_{60}$.
Hence $A_5$ is the only finite group with $\hm(G)=1800/599$.
Halder and Ballal (2026) obtained the first and last results by different methods, and our third result sharpens a bound in their paper.
\end{abstract}

\begin{quotation}

\end{quotation}

\thispagestyle{empty}

\section{\bf Introduction}

Invariants defined by element orders have been used to obtain solvability criteria and characterizations of simple groups.
Let $G$ be a finite group. For $x\in G$ let $o(x)$ denote the order of $x$, and define
\[
 m(G)=\sum_{x\in G}\frac1{o(x)},\qquad \hm(G)=\frac{|G|}{m(G)},
\]
so that $\hm(G)$ is the harmonic mean of the element orders of $G$.
Ple\c{s}ca and T\u{a}rn\u{a}uceanu introduced this invariant in connection with groups whose harmonic mean of element orders is an integer (cf.\ \cite{PT0}).
The sum $m(G)$ was studied earlier. Kuang, Lu, Meng and Zhang proved that a nonsolvable group $G$ with $m(G)=m(A_5)$ is isomorphic to $A_5$ (cf.\ \cite[Theorem 1.1]{Kuang}).
For the average order $\bar o(G)=\psi(G)/|G|$, where $\psi(G)=\sum_{x\in G}o(x)$, Herzog, Longobardi and Maj proved that $\bar o(G)=\bar o(A_5)$ if and only if $G\cong A_5$ (cf.\ \cite{HLM}), and T\u{a}rn\u{a}uceanu proved the solvable case independently (cf.\ \cite{Tar}).

Using a theorem of Potter (cf.\ \cite[Theorem 3.3]{Pot}), Ple\c{s}ca and T\u{a}rn\u{a}uceanu proved that $\hm(G)<60/23$ implies that $G$ is solvable (cf.\ \cite{PT}).
Since
\[
 \hm(A_5)=\frac{1800}{599}\approx 3.005,
\]
they asked whether $\hm(G)<\hm(A_5)$ already implies solvability and whether $A_5$ is determined by the value of $\hm$.
Khalili Asboei proved that $\hm(G)\le 30/11\approx 2.727$ implies solvability and that $\hm(S)\ge\hm(A_5)$ for every non-abelian finite simple group $S$, with equality only for $S\cong A_5$ (cf.\ \cite{KA}).
This characterizes $A_5$ only among non-abelian simple groups and leaves open whether $\hm$ determines $A_5$ among all finite groups. We answer both questions of Ple\c{s}ca and T\u{a}rn\u{a}uceanu and also determine the second smallest value of $\hm$ on nonsolvable groups.

Our main result is the following.

\begin{thm}\label{thm:main}
Let $G$ be a finite nonsolvable group. Then $\hm(G)\ge 1800/599$, and equality holds if and only if $G\cong A_5$. In particular, every finite group $G$ with $\hm(G)<\hm(A_5)$ is solvable.
\end{thm}

Since $60/23\approx2.609<30/11\approx2.727<1800/599$, Theorem~\ref{thm:main} contains the solvability criteria of \cite{PT} and \cite{KA}, and its special case for non-abelian simple groups is the statement for simple groups in \cite{KA}.

Moreover, $\hm(A_5)$ is isolated among the values of $\hm$ on nonsolvable groups, and we determine the second smallest value.

\begin{thm}\label{thm:second}
Let $G$ be a finite nonsolvable group with $G\not\cong A_5$, and let $R=R(G)$ be its solvable radical.
\begin{enumerate}
\item[(a)] If $G/R\cong A_5$, then $\hm(G)\ge 3600/1063>3.386$.
\item[(b)] If $|\Soc(G/R)|<5616$, then $\hm(G)\ge 600/179=\hm(S_5)\approx 3.352$, with equality if and only if $G\cong S_5$.
\item[(c)] $\hm(G)\ge 600/179$, with equality if and only if $G\cong S_5$.
\end{enumerate}
\end{thm}

Here $5616=|\PSL_3(3)|$ is the order of the smallest non-abelian simple group that does not occur as a socle in Table~\ref{tab:main}, and the only non-simple socle in the table is $A_5\times A_5$. Part (b) is a special case of (c), but its proof uses Theorem~\ref{thm:Laffey} instead of the bound of Burness and Scott (Lemma~\ref{lem:BS}).

The proof proceeds in the following steps.
\begin{enumerate}
\item[(1)] Reduce to groups with trivial solvable radical by Lemma~\ref{lem:quot}.
\item[(2)] Bound the number of involutions by the Frobenius--Schur count, Gallagher's inequality and the bound $k(S)\le|S|^{0.41}$ of \cite{FG} (Lemma~\ref{lem:invol}).
\item[(3)] Bound the number of elements of order $3$ by Laffey's theorem (Theorem~\ref{thm:Laffey}).
\item[(4)] Compute $\hm(G)$ for the $32$ groups with socle of order less than $5616$ (Table~\ref{tab:main}).
\item[(5)] For Theorem~\ref{thm:second}(a), analyse the cosets of a minimal normal subgroup (Section~\ref{sec:ext}).
\item[(6)] For Theorem~\ref{thm:second}(c), bound the number of elements of order $3$ by a theorem of Burness and Scott (Lemma~\ref{lem:BS}), and compute $\hm(G)$ for $6$ further groups (Table~\ref{tab:second}, Section~\ref{sec:second}).
\item[(7)] For solvable groups, analyse a chief series (Section~\ref{sec:solv}).
\end{enumerate}

The proof of Theorem~\ref{thm:main} depends on the classification of finite simple groups (CFSG) through the class number bound of \cite{FG} and the list of non-abelian simple groups of order less than $5616$. The proof of Theorem~\ref{thm:second}(c) also depends on CFSG through the bound of \cite{BS} (Lemma~\ref{lem:BS}).

Halder and Ballal proved Theorem~\ref{thm:main} and Corollary~\ref{cor:A5} by different methods (cf.\ \cite{HB}, arXiv, 11 December 2026). They use Potter's bound for automorphisms inverting many elements, the bound of Burness and Scott for the number of elements of order $3$ (cf.\ \cite{BS}), bounds for sums of character degrees and the classification in \cite{HLM}. We use \cite{FG}, Laffey's theorem and a computation. Both proofs reduce to groups with trivial solvable radical (Lemma~\ref{lem:quot}, \cite[Lemma 2.6]{HB}).
In Section~\ref{sec:solv} we follow \cite[Section 4]{HB} with sharper estimates. Theorem~\ref{thm:solv} strengthens \cite[Proposition 4.3]{HB}, which gives $\hm(G)\ge100/33$ for finite solvable groups $G\not\cong D_{30}$ with $15\mid|G|$.
Besides a different proof of the main theorem, the new contributions of this note are Theorem~\ref{thm:second} and the sharp classification in Theorem~\ref{thm:solv}.
Corollary~\ref{cor:A5} answers the second question of \cite{PT} by showing that $\hm$ determines $A_5$ among all finite groups. Its proof combines Proposition~\ref{prop:60}, which shows that a solvable group with $\hm(G)=1800/599$ has order divisible by $60$, with Theorem~\ref{thm:solv}, which shows that a solvable group of order divisible by $15$ with $\hm(G)\le 40/13$ is isomorphic to $D_{30}$ or $D_{60}$.

\section{\bf Notation and preliminaries}

We fix notation and collect the results needed later.
Throughout, $G$ is a finite group and $n=|G|$. We write $m_k(G)$ for the number of elements of order $k$ in $G$, $k(G)$ for the number of conjugacy classes, $\Irr(G)$ for the set of complex irreducible characters, $R(G)$ for the solvable radical (the largest solvable normal subgroup) and $\Soc(G)$ for the socle of $G$. Let $t=m_2(G)$ and $u=m_3(G)$.
The trivial group is denoted by $\triv$. For an abelian group $A$ let $\Dih(A)=A\rtimes C_2$ be the generalized dihedral group, with the involution acting by inversion. For a prime $p$ let $v_p$ denote the $p$-adic valuation. We write $D_{2k}=\Dih(C_k)$ for the dihedral group of order $2k$ ($k\ge3$, odd or even), so $D_{30}$ and $D_{60}$ have orders $30$ and $60$.

\begin{lem}\label{lem:quot}
Let $N\trianglelefteq G$ and $g\in G$. Then
\begin{equation}\label{eq:coset}
 \sum_{y\in gN}\frac1{o(y)}\le\frac{|N|}{o(gN)},
\end{equation}
with equality if and only if $o(y)=o(gN)$ for all $y\in gN$. Consequently $m(G)\le|N|\,m(G/N)$ and $\hm(G)\ge\hm(G/N)$. Moreover, the following are equivalent.
\begin{enumerate}
\item[(a)] $m(G)=|N|\,m(G/N)$.
\item[(b)] $\hm(G)=\hm(G/N)$.
\item[(c)] $N=\triv$.
\end{enumerate}
\end{lem}
\begin{proof}
Let $y\in gN$. Then $o(gN)=o(yN)$ divides $o(y)$, so $1/o(y)\le1/o(gN)$. Summing over the $|N|$ elements of $gN$ gives \eqref{eq:coset} and the equality criterion. Summing \eqref{eq:coset} over all cosets of $N$ gives $m(G)\le|N|\,m(G/N)$, hence $\hm(G)=|G|/m(G)\ge|G|/(|N|\,m(G/N))=\hm(G/N)$. This also shows that (a) and (b) are equivalent.
Now assume (a). Then equality holds in \eqref{eq:coset} for every coset. For the coset $N$ this means that every $y\in N$ has order $1$, so $N=\triv$. The converse is obvious.
\end{proof}

\begin{lem}\label{lem:FS}
For every finite group $G$ we have $t+1\le\sqrt{k(G)|G|}$.
\end{lem}
\begin{proof}
For $\chi\in\Irr(G)$ let $\nu(\chi)=|G|^{-1}\sum_{x\in G}\chi(x^2)$ be the Frobenius--Schur indicator of $\chi$. By the Frobenius--Schur theorem, $\nu(\chi)\in\{0,1,-1\}$ (cf.\ \cite[Chapter 4]{Isaacs}). Let $\rho=\sum_{\chi\in\Irr(G)}\chi(1)\chi$ be the regular character. Then $\rho(1)=|G|$ and $\rho(y)=0$ for $y\ne1$. Interchanging the order of summation gives
\[
 \sum_{\chi\in\Irr(G)}\nu(\chi)\chi(1)=\frac1{|G|}\sum_{\chi\in\Irr(G)}\chi(1)\sum_{x\in G}\chi(x^2)=\frac1{|G|}\sum_{x\in G}\rho(x^2)=\#\{x\in G\mid x^2=1\}=t+1.
\]
By the Cauchy--Schwarz inequality and $\sum_\chi\chi(1)^2=|G|$,
\[
 t+1\le\sum_{\chi\in\Irr(G)}|\nu(\chi)|\chi(1)\le\Big(\sum_{\chi\in\Irr(G)}1\Big)^{1/2}\Big(\sum_{\chi\in\Irr(G)}\chi(1)^2\Big)^{1/2}=\sqrt{k(G)|G|}.\qedhere
\]
\end{proof}

\begin{lem}[{\cite{Gal}}]\label{lem:Gal}
If $N\trianglelefteq G$, then $k(G)\le k(N)\,k(G/N)$.
\end{lem}

\begin{prop}[{\cite[Proposition 5.3]{FG}}]\label{prop:FG}
If $G$ is a finite almost simple group, then $k(G)\le|G|^{0.41}$. In particular $k(S)\le|S|^{0.41}$ for every non-abelian finite simple group $S$.
\end{prop}

The proposition is stated in \cite{FG} for all finite almost simple groups (see p.~3052 of the published version). Its proof treats alternating and symmetric groups by explicit estimates and the remaining groups by \cite[Corollary 5.1]{FG}, bounds on outer automorphism groups and a computation for small cases. We use only the statement for simple groups. The proof uses CFSG.

\begin{thm}[{\cite{Laf}}]\label{thm:Laffey}
Let $p$ be a prime dividing $|G|$, and assume that $G$ is not a $p$-group. Then
\[
 |\{x\in G\mid x^p=1\}|\le\frac p{p+1}|G|.
\]
\end{thm}

We use Theorem~\ref{thm:Laffey} only for $p=3$. If $G$ is not a $3$-group, then $u+1=|\{x\in G\mid x^3=1\}|\le\frac34|G|$, which is obvious if $3\nmid|G|$ since then $u=0$. Laffey's theorem does not depend on CFSG.

\begin{lem}\label{lem:socle}
Let $G\ne\triv$ be a finite group with $R(G)=\triv$ and $N=\Soc(G)$. Then $N$ is a direct product of non-abelian simple groups, $C_G(N)=\triv$, and conjugation embeds $G$ in $\Aut(N)$ with $N$ mapped onto $\Inn(N)$.
Conversely, if $N$ is a direct product of non-abelian simple groups and $\Inn(N)\le G\le\Aut(N)$, then $R(G)=\triv$ and $\Soc(G)=\Inn(N)$.
\end{lem}
\begin{proof}
Let $M$ be a minimal normal subgroup of $G$. Then $M$ is a direct product of isomorphic simple groups. If these are abelian, then $M$ is a solvable normal subgroup, so $M\le R(G)=\triv$, a contradiction. Hence every minimal normal subgroup, and therefore $N$, is a direct product of non-abelian simple groups. In particular $Z(N)=\triv$. Suppose that $C_G(N)\ne\triv$. Then $C_G(N)$ is a nontrivial normal subgroup of $G$ and contains a minimal normal subgroup of $G$, which lies in $N$. But $C_G(N)\cap N=Z(N)=\triv$, a contradiction. Therefore $C_G(N)=\triv$ and conjugation embeds $G$ in $\Aut(N)$.

Conversely, let $\Inn(N)\le G\le\Aut(N)$ and identify $N$ with $\Inn(N)$. Let $\sigma\in\Aut(N)$ centralize $\Inn(N)$. For $n\in N$ we have $\sigma\iota_n\sigma^{-1}=\iota_{\sigma(n)}$, so $\iota_{\sigma(n)}=\iota_n$ and $\sigma(n)n^{-1}\in Z(N)=\triv$. Hence $\sigma=1$ and $C_G(N)=\triv$.
The group $R(G)\cap N$ is a solvable normal subgroup of $N$ and hence trivial, since the normal subgroups of a direct product of non-abelian simple groups are products of some of the factors. Thus $[R(G),N]\le R(G)\cap N=\triv$ and $R(G)\le C_G(N)=\triv$.
Let $M$ be a minimal normal subgroup of $G$. Then $M\cap N\ne\triv$, since otherwise $[M,N]=\triv$ and $M\le C_G(N)=\triv$. As $M\cap N$ is normal in $G$, minimality gives $M\le N$. Conversely, let $S_1,\dots,S_j$ be the simple factors of $N$. The group $G$ permutes them, and for every orbit $\mathcal O$ the product $\prod_{S\in\mathcal O}S$ is a minimal normal subgroup of $G$, because every normal subgroup of $N$ is a product of factors. Since $N$ is the product of these subgroups over all orbits, $\Soc(G)=N$.
\end{proof}

\section{\bf Groups with trivial solvable radical}

In this section we prove Theorem~\ref{thm:main} for groups with trivial solvable radical, treating the cases $|\Soc(G)|\ge5616$ (Proposition~\ref{prop:large}) and $|\Soc(G)|<5616$ (Proposition~\ref{prop:small}) separately.

\begin{lem}\label{lem:invol}
Let $G\ne\triv$ be a finite group with $R(G)=\triv$ and $N=\Soc(G)$. Then $t+1\le|G|\cdot|N|^{-0.295}$.
\end{lem}
\begin{proof}
By Lemma~\ref{lem:socle}, $N=S_1\times\dots\times S_j$ with non-abelian simple groups $S_i$. The class number is multiplicative on direct products, so Proposition~\ref{prop:FG} gives $k(N)=\prod_ik(S_i)\le\prod_i|S_i|^{0.41}=|N|^{0.41}$. Lemma~\ref{lem:Gal} and $k(G/N)\le|G/N|$ then give $k(G)\le|N|^{0.41}|G/N|$. Now Lemma~\ref{lem:FS} implies
\[
 t+1\le\sqrt{|N|^{0.41}|G/N|\cdot|N|\,|G/N|}=|N|^{0.705}|G/N|=|G|\cdot|N|^{-0.295},
\]
since $\frac12(0.41+1)=0.705$ and $1-0.705=0.295$.
\end{proof}

The bound of Lemma~\ref{lem:invol} is uniform in $|G/N|$. Only the exponent of $|N|$ enters, even when $n=|G|$ is much larger than $|N|$.

\begin{rem}\label{rem:exponent}
The exponent $0.41$ is essentially sharp for almost simple groups, since $k(S_5)=7$ and $120^{0.41}\approx7.12$. Among the almost simple groups of Table~\ref{tab:main}, the quotient $\log k(G)/\log|G|$ is largest for $S_5$ ($\approx0.4065$), followed by $A_5$ ($\approx0.3931$) and $\PGL_2(7)$ ($\approx0.3777$). Among the simple groups in the table it is largest for $A_5$. For simple groups we use only $k(S)\le|S|^{0.41}$ from \cite{FG}. Groups with non-simple socle, such as $S_5\times S_5$ (which has the same quotient as $S_5$), play no role, since only the simple factors of $\Soc(G)$ enter Lemma~\ref{lem:invol}.
\end{rem}

\begin{lem}\label{lem:ineq}
Let $G$ be a finite group of order $n$. Then $m(G)\le\frac n4+\frac t4+\frac u{12}+\frac34$.
\end{lem}
\begin{proof}
The identity contributes $1$, and elements of order $2$ and $3$ contribute $1/2$ and $1/3$, respectively. The remaining $n-1-t-u$ elements have order at least $4$. Hence
\[
 m(G)\le1+\frac t2+\frac u3+\frac{n-1-t-u}4=\frac n4+\frac t4+\frac u{12}+\frac34.\qedhere
\]
\end{proof}

\begin{prop}\label{prop:large}
Let $G\ne\triv$ be a finite group with $R(G)=\triv$ and $N=\Soc(G)$. Let $n=|G|$ and $\varepsilon=|N|^{-0.295}$. Then
\begin{equation}\label{eq:bound}
 \frac{m(G)}n\le\frac5{16}+\frac\varepsilon4+\frac5{12n}.
\end{equation}
If $|N|\ge5616$, then $m(G)/n<0.33218$, and therefore $\hm(G)>3.0104>1800/599$.
\end{prop}
\begin{proof}
By Lemma~\ref{lem:socle}, $G$ is nonsolvable and hence not a $3$-group. (If $3\nmid|G|$, then $u=0$ and the bound for $u$ below is trivial.) Lemma~\ref{lem:invol} gives $t\le\varepsilon n-1$, and Theorem~\ref{thm:Laffey} with $p=3$ gives $u\le\frac34n-1$. By Lemma~\ref{lem:ineq},
\[
 m(G)\le\frac n4+\frac{\varepsilon n-1}4+\frac{3n/4-1}{12}+\frac34=n\Big(\frac5{16}+\frac\varepsilon4\Big)+\frac5{12},
\]
which is \eqref{eq:bound}. Now assume that $|N|\ge5616$. Then $n\ge|N|\ge5616$. Since $\ln5616>8.6333$, we have $|N|^{0.295}\ge5616^{0.295}>e^{2.5468}>12.76$, so $\varepsilon<1/12.76<0.07837$. Hence
\[
 \frac{m(G)}n<\frac5{16}+\frac{0.07837}4+\frac5{12\cdot5616}<0.3125+0.019593+0.000075<0.33218.
\]
Since $1/0.33218>3.0104$ and $599/1800=0.33277\ldots>0.33218$, both statements follow.
\end{proof}

\begin{rem}\label{rem:5616}
With $n=|N|$, the right-hand side of \eqref{eq:bound} is smaller than $599/1800$ once $|N|$ exceeds about $5060$. The threshold $5616$ is the order of the first non-abelian simple group beyond this point. We use Theorem~\ref{thm:Laffey} because it is a published theorem independent of CFSG. The price is that groups with socle of order less than $5616$ must be treated separately (Proposition~\ref{prop:small}).
With the bound $u\le n/2-1$ for nonsolvable groups of McCulloch and Lee (cf.\ \cite{MY}) instead, the same argument would work for $|N|\ge489$ (taking the term $5/(12n)$ in \eqref{eq:bound} into account, whereas $u\le n/2$ gives $495$), hence for all $|N|\ge504$, and only the nine groups with socle $A_5$, $\PSL_2(7)$ or $A_6$ would remain. Since \cite{MY} is a preprint, we do not rely on it.
With the bound $u\le 7n/20-1$ of Burness and Scott (Lemma~\ref{lem:BS}), the argument works for $|N|\ge211$, hence for all $|N|\ge360$ (see Proposition~\ref{prop:second} and Remark~\ref{rem:BS2}).
\end{rem}

\begin{prop}\label{prop:small}
Let $G\ne\triv$ be a finite group with $R(G)=\triv$ and $|\Soc(G)|<5616$. Then $G$ is isomorphic to one of the $32$ groups in Table~\ref{tab:main}, and these $32$ groups are pairwise non-isomorphic. Moreover $\hm(G)\ge1800/599$, with equality only for $G\cong A_5$, and if $G\not\cong A_5$, then $\hm(G)\ge600/179$, with equality only for $G\cong S_5$.
\end{prop}
\begin{proof}
By Lemma~\ref{lem:socle}, $N=\Soc(G)=S_1\times\dots\times S_j$ with non-abelian simple groups $S_i$. The non-abelian simple groups of order less than $5616$ are
\[
 A_5,\ \PSL_2(7),\ A_6,\ \PSL_2(8),\ \PSL_2(11),\ \PSL_2(13),\ \PSL_2(17),\ A_7,\ \PSL_2(19),\ \PSL_2(16),
\]
of orders $60,168,360,504,660,1092,2448,2520,3420,4080$ (cf.\ \cite{Atlas}). Every non-abelian simple group has order at least $60$, and $60\cdot168>5616$. Hence either $j=1$ and $N$ is one of these ten groups, or $j=2$ and $N\cong A_5\times A_5$ (of order $3600$).
By Lemma~\ref{lem:socle}, the groups $G$ with $R(G)=\triv$ and $\Soc(G)\cong N$ are, up to isomorphism, the preimages in $\Aut(N)$ of the subgroups of $\Out(N)$, and conjugate subgroups of $\Out(N)$ give isomorphic groups.
We have $\Out(N)\cong C_2$ for $N\in\{A_5,\PSL_2(7),\PSL_2(11),\PSL_2(13),\PSL_2(17),A_7,\PSL_2(19)\}$, $\Out(A_6)\cong C_2\times C_2$, $\Out(\PSL_2(8))\cong C_3$, $\Out(\PSL_2(16))\cong C_4$ and $\Out(A_5\times A_5)\cong C_2\wr C_2\cong D_8$ (cf.\ \cite{Atlas}). These groups have $2$, $5$, $2$, $3$ and $8$ conjugacy classes of subgroups, respectively. This gives $7\cdot2+5+2+3+8=32$ groups, listed in Table~\ref{tab:main}. For $N=A_6$, the three subgroups of order $2$ of $\Out(A_6)$ give $S_6$, $\PGL_2(9)$ and $M_{10}$, and $\Out(A_6)$ itself gives $\Aut(A_6)=\PGaL_2(9)$.
The element order distributions in Table~\ref{tab:main} were computed with GAP (see Remark~\ref{rem:gap}), and $m(G)=\sum_km_k(G)/k$ gives $\hm(G)$. The $32$ values of $\hm(G)$ are pairwise distinct, so the $32$ groups are pairwise non-isomorphic. The table shows that $\hm(A_5)=1800/599$ is the smallest value and $\hm(S_5)=600/179$ the second smallest, each attained by exactly one group.
\end{proof}

\begin{rem}\label{rem:gap}
Table~\ref{tab:main} was computed with GAP 4.12.1 (packages SmallGrp 1.5.3 and TransGrp 3.6.5). The program constructs $\Aut(N)$ with \texttt{AutomorphismGroup} (and $S_5\wr C_2$ with \texttt{WreathProduct}), takes the preimages of representatives of the conjugacy classes of subgroups of $\Out(N)$, and computes $m(G)=\sum_K|K|/o(x_K)$, where $K$ runs over the conjugacy classes of $G$ and $x_K\in K$. The nine rows with socle $A_5$, $\PSL_2(7)$ or $A_6$ also agree with the class data in \cite{Atlas}.
All $32$ rows (element order distributions, $m(G)$ and $\hm(G)$) were also recomputed independently by enumerating the elements of each group as permutations (on the projective line over a finite field for $\PSL_2(q)$, $\PGL_2(q)$, $\PGaL_2(q)$ and the groups between them), and the results agree with the table.

In Table~\ref{tab:main}, an entry $k^{(c)}$ in the third column means $m_k(G)=c$. Note that $m_1(G)=1$, and orders $k\ge2$ that are not listed do not occur.
For $N=A_5\times A_5$, the group $G$ is the preimage in $\Aut(N)=S_5\wr C_2$ of a subgroup $H\le\Out(N)=C_2\wr C_2$. Let $w$ be the coordinate swap and $\sigma\in S_5\setminus A_5$. The eight groups are $A_5\times A_5$ ($H=1$), $(A_5\times A_5).2_d=\{(a,b)\in S_5\times S_5\mid\operatorname{sgn}a=\operatorname{sgn}b\}$ ($H$ the centre), $A_5\times S_5$ ($H$ generated by the image of $(1,\sigma)$), $A_5\wr C_2=(A_5\times A_5)\rtimes\langle w\rangle$, $(A_5\times A_5).2^2=\langle(A_5\times A_5).2_d,w\rangle$, $S_5\times S_5$ ($H$ the Klein four-group of coordinate sign changes), $(A_5\times A_5).4=\langle A_5\times A_5,(\sigma,1)w\rangle$ ($H$ cyclic of order $4$) and $S_5\wr C_2$ ($H=\Out(N)$).
The group $\PSL_2(16).2$ is the extension by the field automorphism of order $2$.
\end{rem}

{\footnotesize\setlength{\tabcolsep}{3pt}
\begin{longtable}{lrp{0.42\textwidth}rrr}
\caption{The $32$ groups $G$ with $R(G)=\triv$ and $|\Soc(G)|<5616$, ordered by $\hm(G)$.}\label{tab:main}\\
\toprule
$G$ & $|G|$ & element orders $k^{(m_k(G))}$, $k\ge2$ & $m(G)$ & $\hm(G)$ & $\approx$\\
\midrule
\endfirsthead
\toprule
$G$ & $|G|$ & element orders $k^{(m_k(G))}$, $k\ge2$ & $m(G)$ & $\hm(G)$ & $\approx$\\
\midrule
\endhead
\bottomrule
\endfoot
$A_5$ & 60 & 2$^{(15)}$, 3$^{(20)}$, 5$^{(24)}$ & $599/30$ & $1800/599$ & 3.0050\\
$S_5$ & 120 & 2$^{(25)}$, 3$^{(20)}$, 4$^{(30)}$, 5$^{(24)}$, 6$^{(20)}$ & $179/5$ & $600/179$ & 3.3520\\
$\PSL_2(7)$ & 168 & 2$^{(21)}$, 3$^{(56)}$, 4$^{(42)}$, 7$^{(48)}$ & $998/21$ & $1764/499$ & 3.5351\\
$A_6$ & 360 & 2$^{(45)}$, 3$^{(80)}$, 4$^{(90)}$, 5$^{(144)}$ & $1522/15$ & $2700/761$ & 3.5480\\
$S_6$ & 720 & 2$^{(75)}$, 3$^{(80)}$, 4$^{(180)}$, 5$^{(144)}$, 6$^{(240)}$ & $5369/30$ & $21600/5369$ & 4.0231\\
$\PGL_2(7)$ & 336 & 2$^{(49)}$, 3$^{(56)}$, 4$^{(42)}$, 6$^{(56)}$, 7$^{(48)}$, 8$^{(84)}$ & $1139/14$ & $4704/1139$ & 4.1299\\
$M_{10}$ & 720 & 2$^{(45)}$, 3$^{(80)}$, 4$^{(270)}$, 5$^{(144)}$, 8$^{(180)}$ & $5069/30$ & $21600/5069$ & 4.2612\\
$A_7$ & 2520 & 2$^{(105)}$, 3$^{(350)}$, 4$^{(630)}$, 5$^{(504)}$, 6$^{(210)}$, 7$^{(720)}$ & $59464/105$ & $33075/7433$ & 4.4498\\
$\PSL_2(11)$ & 660 & 2$^{(55)}$, 3$^{(110)}$, 5$^{(264)}$, 6$^{(110)}$, 11$^{(120)}$ & $16193/110$ & $72600/16193$ & 4.4834\\
$\PGL_2(9)$ & 720 & 2$^{(81)}$, 3$^{(80)}$, 4$^{(90)}$, 5$^{(144)}$, 8$^{(180)}$, 10$^{(144)}$ & $4691/30$ & $21600/4691$ & 4.6046\\
$\PGaL_2(9)$ & 1440 & 2$^{(111)}$, 3$^{(80)}$, 4$^{(360)}$, 5$^{(144)}$, 6$^{(240)}$, 8$^{(360)}$, 10$^{(144)}$ & $9041/30$ & $43200/9041$ & 4.7782\\
$\PSL_2(8)$ & 504 & 2$^{(63)}$, 3$^{(56)}$, 7$^{(216)}$, 9$^{(168)}$ & $4229/42$ & $21168/4229$ & 5.0054\\
$\PSL_2(13)$ & 1092 & 2$^{(91)}$, 3$^{(182)}$, 6$^{(182)}$, 7$^{(468)}$, 13$^{(168)}$ & $39545/182$ & $198744/39545$ & 5.0258\\
$S_7$ & 5040 & 2$^{(231)}$, 3$^{(350)}$, 4$^{(840)}$, 5$^{(504)}$, 6$^{(1470)}$, 7$^{(720)}$, 10$^{(504)}$, 12$^{(420)}$ & $205217/210$ & $1058400/205217$ & 5.1575\\
$\PGL_2(11)$ & 1320 & 2$^{(121)}$, 3$^{(110)}$, 4$^{(110)}$, 5$^{(264)}$, 6$^{(110)}$, 10$^{(264)}$, 11$^{(120)}$, 12$^{(220)}$ & $41653/165$ & $217800/41653$ & 5.2289\\
$\PGaL_2(8)$ & 1512 & 2$^{(63)}$, 3$^{(224)}$, 6$^{(504)}$, 7$^{(216)}$, 9$^{(504)}$ & $11677/42$ & $63504/11677$ & 5.4384\\
$(A_5\times A_5).2_d$ & 7200 & 2$^{(355)}$, 3$^{(440)}$, 4$^{(1500)}$, 5$^{(624)}$, 6$^{(1400)}$, 10$^{(720)}$, 12$^{(1200)}$, 15$^{(960)}$ & $12943/10$ & $72000/12943$ & 5.5629\\
$A_5\times A_5$ & 3600 & 2$^{(255)}$, 3$^{(440)}$, 5$^{(624)}$, 6$^{(600)}$, 10$^{(720)}$, 15$^{(960)}$ & $19079/30$ & $108000/19079$ & 5.6607\\
$\PSL_2(17)$ & 2448 & 2$^{(153)}$, 3$^{(272)}$, 4$^{(306)}$, 8$^{(612)}$, 9$^{(816)}$, 17$^{(288)}$ & $43735/102$ & $249696/43735$ & 5.7093\\
$(A_5\times A_5).2^2$ & 14400 & 2$^{(475)}$, 3$^{(440)}$, 4$^{(3300)}$, 5$^{(624)}$, 6$^{(3800)}$, 10$^{(3600)}$, 12$^{(1200)}$, 15$^{(960)}$ & $24923/10$ & $144000/24923$ & 5.7778\\
$A_5\wr C_2$ & 7200 & 2$^{(315)}$, 3$^{(440)}$, 4$^{(900)}$, 5$^{(624)}$, 6$^{(1800)}$, 10$^{(2160)}$, 15$^{(960)}$ & $37049/30$ & $216000/37049$ & 5.8301\\
$\PGL_2(13)$ & 2184 & 2$^{(169)}$, 3$^{(182)}$, 4$^{(182)}$, 6$^{(182)}$, 7$^{(468)}$, 12$^{(364)}$, 13$^{(168)}$, 14$^{(468)}$ & $99793/273$ & $596232/99793$ & 5.9747\\
$\PSL_2(19)$ & 3420 & 2$^{(171)}$, 3$^{(380)}$, 5$^{(684)}$, 9$^{(1140)}$, 10$^{(684)}$, 19$^{(360)}$ & $321469/570$ & $1949400/321469$ & 6.0640\\
$S_5\times S_5$ & 14400 & 2$^{(675)}$, 3$^{(440)}$, 4$^{(2460)}$, 5$^{(624)}$, 6$^{(3240)}$, 10$^{(1200)}$, 12$^{(2400)}$, 15$^{(960)}$, 20$^{(1440)}$, 30$^{(960)}$ & $67589/30$ & $432000/67589$ & 6.3916\\
$(A_5\times A_5).4$ & 14400 & 2$^{(355)}$, 3$^{(440)}$, 4$^{(2700)}$, 5$^{(624)}$, 6$^{(1400)}$, 8$^{(3600)}$, 10$^{(720)}$, 12$^{(3600)}$, 15$^{(960)}$ & $22443/10$ & $48000/7481$ & 6.4163\\
$A_5\times S_5$ & 7200 & 2$^{(415)}$, 3$^{(440)}$, 4$^{(480)}$, 5$^{(624)}$, 6$^{(1520)}$, 10$^{(960)}$, 12$^{(600)}$, 15$^{(960)}$, 20$^{(720)}$, 30$^{(480)}$ & $11153/10$ & $72000/11153$ & 6.4557\\
$S_5\wr C_2$ & 28800 & 2$^{(795)}$, 3$^{(440)}$, 4$^{(5460)}$, 5$^{(624)}$, 6$^{(5640)}$, 8$^{(3600)}$, 10$^{(4080)}$, 12$^{(4800)}$, 15$^{(960)}$, 20$^{(1440)}$, 30$^{(960)}$ & $132029/30$ & $864000/132029$ & 6.5440\\
$\PSL_2(16){.}2$ & 8160 & 2$^{(323)}$, 3$^{(272)}$, 4$^{(1020)}$, 5$^{(544)}$, 6$^{(1360)}$, 10$^{(1632)}$, 15$^{(1088)}$, 17$^{(1920)}$ & $608077/510$ & $4161600/608077$ & 6.8439\\
$\PGaL_2(16)$ & 16320 & 2$^{(323)}$, 3$^{(272)}$, 4$^{(2380)}$, 5$^{(544)}$, 6$^{(1360)}$, 8$^{(4080)}$, 10$^{(1632)}$, 12$^{(2720)}$, 15$^{(1088)}$, 17$^{(1920)}$ & $1157177/510$ & $8323200/1157177$ & 7.1927\\
$\PGL_2(19)$ & 6840 & 2$^{(361)}$, 3$^{(380)}$, 4$^{(342)}$, 5$^{(684)}$, 6$^{(380)}$, 9$^{(1140)}$, 10$^{(684)}$, 18$^{(1140)}$, 19$^{(360)}$, 20$^{(1368)}$ & $89257/95$ & $649800/89257$ & 7.2801\\
$\PGL_2(17)$ & 4896 & 2$^{(289)}$, 3$^{(272)}$, 4$^{(306)}$, 6$^{(272)}$, 8$^{(612)}$, 9$^{(816)}$, 16$^{(1224)}$, 17$^{(288)}$, 18$^{(816)}$ & $11287/17$ & $83232/11287$ & 7.3741\\
$\PSL_2(16)$ & 4080 & 2$^{(255)}$, 3$^{(272)}$, 5$^{(544)}$, 15$^{(1088)}$, 17$^{(1920)}$ & $17457/34$ & $46240/5819$ & 7.9464\\
\end{longtable}}

\section{\bf Proof of Theorem~\ref{thm:main}}\label{sec:proof1}

We now prove Theorem~\ref{thm:main}.

\begin{proof}[Proof of Theorem~\ref{thm:main}]
Let $G$ be a finite nonsolvable group, $R=R(G)$ and $\bar G=G/R$. Then $\bar G$ is nonsolvable, since otherwise $G$ would be solvable. Moreover $R(\bar G)=\triv$, since the preimage of $R(\bar G)$ is a solvable normal subgroup of $G$ containing $R$. In particular $\bar G\ne\triv$.
If $|\Soc(\bar G)|\ge5616$, then $\hm(\bar G)>1800/599$ by Proposition~\ref{prop:large}. If $|\Soc(\bar G)|<5616$, then $\hm(\bar G)\ge1800/599$, with equality only if $\bar G\cong A_5$, by Proposition~\ref{prop:small}. By Lemma~\ref{lem:quot},
\[
 \hm(G)\ge\hm(\bar G)\ge\frac{1800}{599}.
\]
Now assume that $\hm(G)=1800/599$. Then both inequalities are equalities. By Lemma~\ref{lem:quot}, $\hm(G)=\hm(\bar G)$ forces $R=\triv$, and $\hm(\bar G)=1800/599$ forces $\bar G\cong A_5$. Therefore $G\cong A_5$. Conversely, $\hm(A_5)=1800/599$ by Table~\ref{tab:main}. The last statement of the theorem is the contrapositive of the first.
\end{proof}

\section{\bf Extensions of $A_5$ and the proof of Theorem~\ref{thm:second}(a),(b)}\label{sec:ext}

In this section we study the groups $G$ with $G/R(G)\cong A_5$ and prove Theorem~\ref{thm:second}(a) and (b). Part (c) is proved in Section~\ref{sec:second}.

Let $R\trianglelefteq G$. For a coset $X=gR$ with $o(gR)=e$ we define the \emph{defect} of $X$ by
\[
 \delta(X)=\sum_{y\in X}\Big(\frac1e-\frac1{o(y)}\Big),
\]
which is nonnegative by Lemma~\ref{lem:quot}. Summing over all cosets gives
\begin{equation}\label{eq:defect}
 m(G)=|R|\,m(G/R)-\sum_{X\in G/R}\delta(X).
\end{equation}
For the trivial coset, $\delta(R)=|R|-m(R)$.

\begin{lem}\label{lem:defect}
Let $R\trianglelefteq G$ be an elementary abelian $p$-group, and let $gR\in G/R$ have order $e$ with $p\nmid e$. Then $gR$ contains an element $g'$ of order $e$, and
\[
 \delta(gR)=\Big(|R|-\frac{|R|}{|C_R(g')|}\Big)\frac1e\Big(1-\frac1p\Big).
\]
\end{lem}
\begin{proof}
For $y\in gR$ write $y=y_py_{p'}$, where $y_p$ and $y_{p'}$ are the $p$-part and the $p'$-part of $y$. They commute and are powers of $y$. The image of $y_p$ in $G/R$ is a $p$-element of $\langle yR\rangle$, a group of order $e$, so $y_p\in R$ and $g'=y_{p'}$ lies in $gR$. Now $g'^e\in R$ is a $p'$-element of the $p$-group $R$, so $g'^e=1$. Since $o(g'R)=e$, we get $o(g')=e$.

Write $R$ additively and let $\sigma$ be the automorphism $z\mapsto g'^{-1}zg'$ of $R$. Then $\sigma^e=1$, and for $z\in R$
\[
 (g'z)^e=g'^e(\sigma^{e-1}z+\dots+\sigma z+z)=b(\sigma)z,\qquad b(x)=1+x+\dots+x^{e-1}.
\]
Since $b(\sigma)z\in R$ has order $1$ or $p$, the element $g'z$ has order $e$ if $b(\sigma)z=0$ and order $ep$ otherwise. Let $a(x)=x-1$. Then $a(x)$ and $b(x)$ are coprime in $\mathbb F_p[x]$ because $b(1)=e\ne0$ in $\mathbb F_p$, and $a(\sigma)b(\sigma)=\sigma^e-1=0$. Hence $R=\ker a(\sigma)\oplus\ker b(\sigma)$ with $\ker a(\sigma)=C_R(g')$. Therefore exactly $|\ker b(\sigma)|=|R|/|C_R(g')|$ elements of $gR=\{g'z\mid z\in R\}$ have order $e$, and the remaining $|R|-|R|/|C_R(g')|$ elements have order $ep$. Each of these contributes $\frac1e-\frac1{ep}=\frac1e(1-\frac1p)$ to the defect.
\end{proof}

\begin{lem}\label{lem:defect2}
Let $R\trianglelefteq G$ be an elementary abelian $2$-group and let $gR\in G/R$ have order $2$. If $gR$ contains an involution $g'$, then the number of involutions in $gR$ is $|C_R(g')|$. Otherwise every element of $gR$ has order $4$. In both cases $\delta(gR)\ge\frac14\big(|R|-|C_R(g')|\big)$ for every involution $g'\in gR$, and $\delta(gR)=|R|/4$ if $gR$ contains no involution.
\end{lem}
\begin{proof}
For $y\in gR$ we have $y^2\in R$, so $o(y)\in\{2,4\}$. Let $g'\in gR$ be an involution and $z\in R$. Then $(g'z)^2=(g'zg'^{-1})z$, which is trivial if and only if $g'zg'^{-1}=z^{-1}=z$, that is, $z\in C_R(g')$. The defect is $\frac12-\frac14$ times the number of elements of order $4$ in $gR$.
\end{proof}

\begin{prop}\label{prop:A5ext}
Let $G$ be a finite group with $G/R(G)\cong A_5$ and $R(G)\ne\triv$. Then
\[
 \frac{m(G)}{|G|}\le\frac{599}{1800}-\frac9{240}=\frac{1063}{3600}\quad\text{and hence}\quad \hm(G)\ge\frac{3600}{1063}>3.386.
\]
\end{prop}
\begin{proof}
Let $R=R(G)$, and choose $M\trianglelefteq G$ with $M<R$, maximal with these properties. Then $R/M$ is a minimal normal subgroup of $G/M$, and $R(G/M)=R/M$ since $(G/M)/(R/M)\cong A_5$. By Lemma~\ref{lem:quot}, $\hm(G)\ge\hm(G/M)$, so we may replace $G$ by $G/M$ and assume that $R$ is a minimal normal subgroup of $G$. Being solvable, $R$ is an elementary abelian $p$-group of order $r=p^a$.
Since $C_G(R)\ge R$ and $C_G(R)/R$ is normal in $G/R\cong A_5$, either $C_G(R)=G$ or $C_G(R)=R$.

Since $m(A_5)=599/30$ and $|G|=60r$, by \eqref{eq:defect} it suffices to show that $\sum_X\delta(X)\ge\frac94r$, because then $m(G)\le r\big(\frac{599}{30}-\frac94\big)$. The group $A_5$ has $15$ elements of order $2$, $20$ of order $3$ and $24$ of order $5$, so $G/R$ has $15$, $20$ and $24$ cosets of these orders, respectively. For the trivial coset, $\delta(R)=r-m(R)=(r-1)(1-\frac1p)$.

\emph{Case A, $C_G(R)=G$.} Then $R$ is central and minimal normal, so $r=p$ and $C_R(g')=R$ for all $g'$. By Lemma~\ref{lem:defect}, every coset of order $e$ with $p\nmid e$ has defect $(p-1)^2/(pe)$. If $p=2$, then the $20$ cosets of order $3$, the $24$ cosets of order $5$ and the trivial coset give
\[
 \sum_X\delta(X)\ge\frac12+\frac{20}6+\frac{24}{10}=\frac{187}{30}=\frac{187}{60}\,r>\frac94r.
\]
If $p$ is odd, then the $15$ cosets of order $2$ give $\sum_X\delta(X)\ge\frac{15(p-1)^2}{2p}=\frac{15(p-1)^2}{2p^2}\,r\ge\frac{10}3\,r$, since the middle expression is increasing in $p\ge3$.

\emph{Case B, $C_G(R)=R$.} Then $G/R\cong A_5$ acts faithfully on $R$, so $A_5$ embeds in $\mathrm{GL}_a(p)$ and $a\ge2$. For $p=2$ even $a\ge4$, since $5\nmid|\mathrm{GL}_3(2)|=168$, and hence $r\ge16$.

Let $p=2$ and let $gR$ be a coset of order $2$. If $gR$ contains no involution, then $\delta(gR)=r/4$. Otherwise let $g'\in gR$ be an involution. Since $g'R\ne R$ acts nontrivially on $R$, $C_R(g')$ is a proper subgroup, so $|C_R(g')|\le r/2$ and $\delta(gR)\ge r/8$ by Lemma~\ref{lem:defect2}. Using $\delta(R)=(r-1)/2\ge\frac{15}{32}r$ (as $r\ge16$), we obtain $\sum_X\delta(X)\ge15\cdot\frac r8+\frac{15}{32}r=\frac{75}{32}r>\frac94r$.

Let $p$ be odd, let $gR$ be a coset of order $2$ and let $g'\in gR$ be the involution of Lemma~\ref{lem:defect}. Suppose that $C_R(g')=\triv$. For $z\in R$ the element $z\cdot g'zg'^{-1}$ is centralized by $g'$ and hence trivial. Thus $g'$ acts on $R$ by inversion, which is central in $\Aut(R)$. Then the image of $g'R$ under the faithful action is a nontrivial central element of $A_5$, a contradiction. Therefore $|C_R(g')|\ge p\ge3$, and Lemma~\ref{lem:defect} gives $\delta(gR)\ge r\cdot\frac23\cdot\frac12\cdot\frac23=\frac29r$. The $15$ cosets of order $2$ give $\sum_X\delta(X)\ge\frac{10}3r$.

In all cases $\sum_X\delta(X)>\frac94r$, and $\frac{599}{1800}-\frac{9/4}{60}=\frac{1063}{3600}$.
\end{proof}

\begin{rem}\label{rem:A5ext}
The bound of Proposition~\ref{prop:A5ext} is not attained, because the proof gives $\sum_X\delta(X)>\frac94r$ strictly in every case (in Case B with $p=2$ because $r\ge16$) and $\hm(G)\ge\hm(G/M)$ by Lemma~\ref{lem:quot}. For comparison, $\hm(C_2\times A_5)=120/(337/10)=1200/337\approx3.561$, which agrees with Case A for $p=2$, and $\hm(\mathrm{SL}_2(5))=120/(131/5)\approx4.580$. Among the groups of order at most $1500$ with $G/R(G)\cong A_5\ne G$, the smallest value of $\hm$ is $\hm(C_2\times A_5)=1200/337$, attained only by $C_2\times A_5$ (see Remark~\ref{rem:data}).
\end{rem}

\begin{proof}[Proof of Theorem~\ref{thm:second}(a) and (b)]
Let $R=R(G)$ and $\bar G=G/R$. As in Section~\ref{sec:proof1}, $\bar G\ne\triv$ and $R(\bar G)=\triv$.

(a) Since $G\not\cong A_5$, we have $R\ne\triv$, and (a) is Proposition~\ref{prop:A5ext}.

(b) Assume that $|\Soc(\bar G)|<5616$. If $\bar G\cong A_5$, then $R\ne\triv$, and (a) gives $\hm(G)\ge3600/1063>600/179$, since $3600\cdot179=644400>637800=600\cdot1063$. Otherwise $\bar G$ is one of the $31$ groups of Table~\ref{tab:main} other than $A_5$, and Lemma~\ref{lem:quot} and Proposition~\ref{prop:small} give $\hm(G)\ge\hm(\bar G)\ge600/179$. If equality holds, then $\hm(G)=\hm(\bar G)$, so $R=\triv$ by Lemma~\ref{lem:quot}, and $\hm(\bar G)=600/179$, so $\bar G\cong S_5$. Conversely, $\hm(S_5)=600/179$.
\end{proof}

\begin{rem}\label{rem:second}
By Theorem~\ref{thm:second}(b), $S_5$ has the second smallest value of $\hm$ among the nonsolvable groups $G$ with $|\Soc(G/R(G))|<5616$, and Theorem~\ref{thm:second}(c) extends this to all nonsolvable groups $G\not\cong A_5$. The estimate \eqref{eq:bound} cannot prove this, since it would require $m(G)/|G|\le179/600<5/16$. Even with the bound $u<n/2$ of \cite{MY}, the argument of Proposition~\ref{prop:large} would work only for $|\Soc(G)|\gtrsim2\cdot10^5$, leaving a much longer finite list. In Section~\ref{sec:second} we use the bound of Burness and Scott (Lemma~\ref{lem:BS}) instead. The computations agree with this. Among the nonsolvable groups of order at most $1500$ other than $A_5$, the smallest value of $\hm$ is $\hm(S_5)$ (see Remark~\ref{rem:data}).
\end{rem}

\section{\bf The second smallest value of $\hm$ on nonsolvable groups}\label{sec:second}

In this section we prove Theorem~\ref{thm:second}(c). As noted in Remark~\ref{rem:second}, the estimate \eqref{eq:bound} is too weak for this. Proposition~\ref{prop:large} bounded the number $u$ of elements of order $3$ by Theorem~\ref{thm:Laffey}. Here we use instead the following bound of Burness and Scott, which is sharp for $A_5$ and, like Proposition~\ref{prop:FG}, depends on CFSG.

\begin{lem}[{\cite[Lemma 2.16]{BS}}]\label{lem:BS}
Let $G$ be a finite nonsolvable group. Then $u\le\frac7{20}|G|-1$.
\end{lem}

For $G=A_5$ we have $u=20=\frac7{20}\cdot60-1$. We do not need the case of equality (cf.\ \cite[Remark 2.17]{BS}).

\begin{prop}\label{prop:second}
Let $G\ne\triv$ be a finite group with $R(G)=\triv$ and $N=\Soc(G)$. Let $n=|G|$ and $\varepsilon=|N|^{-0.295}$. Then
\begin{equation}\label{eq:bound2}
 \frac{m(G)}n\le\frac{67}{240}+\frac\varepsilon4+\frac5{12n}.
\end{equation}
\begin{enumerate}
\item[(a)] If $|N|\ge360$, then $m(G)/n<0.32442$, and therefore $\hm(G)>3.0824>1800/599$.
\item[(b)] If $|N|\ge7800$, then $m(G)/n<0.29702$, and therefore $\hm(G)>3.3667>600/179$.
\end{enumerate}
\end{prop}
\begin{proof}
By Lemma~\ref{lem:socle}, $G$ is nonsolvable. Lemma~\ref{lem:invol} gives $t\le\varepsilon n-1$, and Lemma~\ref{lem:BS} gives $u\le\frac7{20}n-1$. By Lemma~\ref{lem:ineq},
\[
 m(G)\le\frac n4+\frac{\varepsilon n-1}4+\frac{7n/20-1}{12}+\frac34=n\Big(\frac{67}{240}+\frac\varepsilon4\Big)+\frac5{12},
\]
which is \eqref{eq:bound2}. Note that $\frac{67}{240}=0.279166\ldots<0.2791667$.

(a) Assume that $|N|\ge360$. Then $n\ge|N|\ge360$. Since $\ln360>5.8861$, we have $|N|^{0.295}\ge360^{0.295}>e^{1.7363}>5.67$, so $\varepsilon<1/5.67<0.176367$. Since $0.176367/4<0.0440918$ and $5/(12\cdot360)<0.0011575$, we obtain
\[
 \frac{m(G)}n<0.2791667+0.0440918+0.0011575<0.32442.
\]
Since $1/0.32442>3.0824$ and $599/1800=0.33277\ldots>0.32442$, (a) follows.

(b) Assume that $|N|\ge7800$. Then $n\ge|N|\ge7800$. Since $\ln7800>8.9618$, we have $|N|^{0.295}\ge7800^{0.295}>e^{2.6437}>14.06$, so $\varepsilon<1/14.06<0.071124$. Since $0.071124/4<0.017781$ and $5/(12\cdot7800)<0.0000535$, we obtain
\[
 \frac{m(G)}n<0.2791667+0.017781+0.0000535<0.29702.
\]
Since $1/0.29702>3.3667$ and $179/600=0.29833\ldots>0.29702$, (b) follows.
\end{proof}

\begin{rem}\label{rem:BS2}
Proposition~\ref{prop:second}(a) gives a second proof of Theorem~\ref{thm:main} that uses only four rows of Table~\ref{tab:main}. Let $G$ be nonsolvable and $\bar G=G/R(G)$. If $|\Soc(\bar G)|\ge360$, then $\hm(G)\ge\hm(\bar G)>1800/599$ by Lemma~\ref{lem:quot} and Proposition~\ref{prop:second}(a). Otherwise $\Soc(\bar G)$ is simple, since $60\cdot60>360$, so $\Soc(\bar G)\cong A_5$ or $\Soc(\bar G)\cong\PSL_2(7)$. By Lemma~\ref{lem:socle}, $\bar G\in\{A_5,S_5,\PSL_2(7),\PGL_2(7)\}$, and we conclude as in Section~\ref{sec:proof1}. This proof also depends on CFSG through Lemma~\ref{lem:BS}. The proof in Section~\ref{sec:proof1} uses Theorem~\ref{thm:Laffey} instead, which is independent of CFSG, but it needs all $32$ groups of Table~\ref{tab:main}.

By Propositions~\ref{prop:small} and~\ref{prop:second}(b), it remains to consider the groups $G$ with $R(G)=\triv$ and $5616\le|\Soc(G)|<7800$.
\end{rem}

\begin{lem}\label{lem:six}
Let $G$ be a finite group with $R(G)=\triv$ and $5616\le|\Soc(G)|<7800$. Then $G$ is isomorphic to one of the six groups in Table~\ref{tab:second}, namely $\PSL_3(3)$, $\PSU_3(3)$, $\PSL_2(23)$ and their automorphism groups $\PSL_3(3).2$, $\PSU_3(3).2$ and $\PGL_2(23)$.
\end{lem}
\begin{proof}
By Lemma~\ref{lem:socle}, $N=\Soc(G)=S_1\times\dots\times S_j$ with non-abelian simple groups $S_i$. If $j\ge2$, then either $N\cong A_5\times A_5$, of order $3600<5616$, or $|N|\ge60\cdot168=10080>7800$. Hence $j=1$ and $N$ is simple. The non-abelian simple groups of order at least $5616$ and less than $7800$ are $\PSL_3(3)$, $\PSU_3(3)$ and $\PSL_2(23)$, of orders $5616$, $6048$ and $6072$, and the next one is $\PSL_2(25)$ of order $7800$ (cf.\ \cite{Atlas}). In all three cases $\Out(N)\cong C_2$, generated by the graph automorphism for $\PSL_3(3)$, the field automorphism for $\PSU_3(3)$ and the diagonal automorphism for $\PSL_2(23)$, so that $\Aut(\PSL_2(23))=\PGL_2(23)$ (cf.\ \cite{Atlas}). By Lemma~\ref{lem:socle}, the groups $G$ with $R(G)=\triv$ and $\Soc(G)\cong N$ are the preimages in $\Aut(N)$ of the subgroups of $\Out(N)$, so $G\cong N$ or $G\cong\Aut(N)$.
\end{proof}

\begin{rem}\label{rem:enum2}
The element order distributions in Table~\ref{tab:second} were computed by enumerating the elements of each group as permutations. The group $\PSL_3(3)$ acts on the $13$ points of the projective plane over $\mathbb F_3$, and $\PSL_3(3).2$ acts on its $26$ points and lines, with the graph automorphism acting as a polarity. The group $\PSU_3(3)$ acts on the $28$ isotropic points of a non-degenerate Hermitian form on $\mathbb F_9^3$, and $\PSU_3(3).2$ is obtained by adding the Frobenius map $x\mapsto x^3$ on coordinates. The groups $\PSL_2(23)$ and $\PGL_2(23)$ act on the projective line over $\mathbb F_{23}$. For the three simple groups the results agree with the class data in \cite{Atlas}. For example, $\PSL_3(3)$ has $117$ involutions and $104+624=728$ elements of order $3$, and $\PSU_3(3)$ has $63$ involutions and $56+672=728$ elements of order $3$. As in Table~\ref{tab:main}, an entry $k^{(c)}$ means $m_k(G)=c$.
\end{rem}

{\footnotesize\setlength{\tabcolsep}{3pt}
\begin{longtable}{lrp{0.42\textwidth}rrr}
\caption{The $6$ groups $G$ with $R(G)=\triv$ and $5616\le|\Soc(G)|<7800$, ordered by $\hm(G)$.}\label{tab:second}\\
\toprule
$G$ & $|G|$ & element orders $k^{(m_k(G))}$, $k\ge2$ & $m(G)$ & $\hm(G)$ & $\approx$\\
\midrule
\endfirsthead
\toprule
$G$ & $|G|$ & element orders $k^{(m_k(G))}$, $k\ge2$ & $m(G)$ & $\hm(G)$ & $\approx$\\
\midrule
\endhead
\bottomrule
\endfoot
$\PSL_{3}(3)$ & 5616 & 2$^{(117)}$, 3$^{(728)}$, 4$^{(702)}$, 6$^{(936)}$, 8$^{(1404)}$, 13$^{(1728)}$ & $73483/78$ & $438048/73483$ & 5.9612\\
$\PSU_{3}(3)$ & 6048 & 2$^{(63)}$, 3$^{(728)}$, 4$^{(504)}$, 6$^{(504)}$, 7$^{(1728)}$, 8$^{(1512)}$, 12$^{(1008)}$ & $42211/42$ & $254016/42211$ & 6.0178\\
$\PSL_{3}(3).2$ & 11232 & 2$^{(351)}$, 3$^{(728)}$, 4$^{(936)}$, 6$^{(2808)}$, 8$^{(2808)}$, 12$^{(1872)}$, 13$^{(1728)}$ & $137365/78$ & $876096/137365$ & 6.3779\\
$\PSU_{3}(3).2$ & 12096 & 2$^{(315)}$, 3$^{(728)}$, 4$^{(756)}$, 6$^{(2520)}$, 7$^{(1728)}$, 8$^{(3024)}$, 12$^{(3024)}$ & $79255/42$ & $508032/79255$ & 6.4101\\
$\PSL_2(23)$ & 6072 & 2$^{(253)}$, 3$^{(506)}$, 4$^{(506)}$, 6$^{(506)}$, 11$^{(2760)}$, 12$^{(1012)}$, 23$^{(528)}$ & $656686/759$ & $2304324/328343$ & 7.0180\\
$\PGL_2(23)$ & 12144 & 2$^{(529)}$, 3$^{(506)}$, 4$^{(506)}$, 6$^{(506)}$, 8$^{(1012)}$, 11$^{(2760)}$, 12$^{(1012)}$, 22$^{(2760)}$, 23$^{(528)}$, 24$^{(2024)}$ & $2033341/1518$ & $18434592/2033341$ & 9.0662\\
\end{longtable}}

\begin{prop}\label{prop:six}
Let $G$ be a finite group with $R(G)=\triv$ and $5616\le|\Soc(G)|<7800$. Then $\hm(G)\ge438048/73483>5.96$, with equality only for $G\cong\PSL_3(3)$. In particular $\hm(G)>600/179$.
\end{prop}
\begin{proof}
By Lemma~\ref{lem:six}, $G$ is one of the six groups of Table~\ref{tab:second}, and $m(G)=\sum_km_k(G)/k$ gives $\hm(G)$. The smallest of the six values is $\hm(\PSL_3(3))=438048/73483=5.9612\ldots$.
\end{proof}

We now prove Theorem~\ref{thm:second}(c).

\begin{proof}[Proof of Theorem~\ref{thm:second}(c)]
Let $G$ be a finite nonsolvable group with $G\not\cong A_5$, $R=R(G)$ and $\bar G=G/R$. As in Section~\ref{sec:proof1}, $\bar G\ne\triv$ and $R(\bar G)=\triv$. Let $N=\Soc(\bar G)$. If $|N|<5616$, then Theorem~\ref{thm:second}(b) gives $\hm(G)\ge600/179$, with equality if and only if $G\cong S_5$. If $5616\le|N|<7800$, then $\hm(G)\ge\hm(\bar G)>600/179$ by Lemma~\ref{lem:quot} and Proposition~\ref{prop:six}. If $|N|\ge7800$, then $\hm(G)\ge\hm(\bar G)>600/179$ by Lemma~\ref{lem:quot} and Proposition~\ref{prop:second}(b). Therefore $\hm(G)\ge600/179$ in all cases, with equality only in the first case, that is, only for $G\cong S_5$. Conversely, $\hm(S_5)=600/179$ by Table~\ref{tab:main}.
\end{proof}

\begin{cor}\label{cor:two}
Let $G$ be a finite group with $\hm(G)<600/179$. Then $G$ is solvable or $G\cong A_5$. In particular, $\hm(A_5)=1800/599$ and $\hm(S_5)=600/179$ are the two smallest values of $\hm$ on finite nonsolvable groups, and each is attained by exactly one group.
\end{cor}
\begin{proof}
This follows from Theorem~\ref{thm:main} and Theorem~\ref{thm:second}(c).
\end{proof}

\begin{rem}
Corollary~\ref{cor:two} concerns nonsolvable groups only, since $\hm(D_{60})=40/13\approx3.077$ lies strictly between $1800/599$ and $600/179$ (cf.\ Theorem~\ref{thm:60}). We do not determine the third smallest value of $\hm$ on nonsolvable groups. Among the groups in Tables~\ref{tab:main} and~\ref{tab:second} it is $\hm(\PSL_2(7))=1764/499\approx3.535$, while $\hm(C_2\times A_5)=1200/337\approx3.561$ (Remark~\ref{rem:A5ext}). For nonsolvable groups $G$ with $G/R(G)\cong A_5\ne G$, Theorem~\ref{thm:second}(a) gives only $\hm(G)\ge3600/1063\approx3.387$.
\end{rem}

We return to solvable groups and to the groups with $\hm(G)=1800/599$.

\section{\bf Groups with $\hm(G)=1800/599$}\label{sec:eq}

By Theorem~\ref{thm:main}, $A_5$ is the only nonsolvable group with $\hm(G)=1800/599$. Solvable groups are treated in this section and in Section~\ref{sec:solv}.

\begin{prop}\label{prop:60}
For every finite group $G$ and every prime $p$ the inequality $v_p(m(G))\ge-1$ holds, and $v_p(m(G))\ge0$ if $p\nmid|G|$. Equivalently, $\rad(\exp G)\cdot m(G)\in\mathbb Z$, where $\rad(e)$ denotes the product of the distinct primes dividing $e$. If $\hm(G)=1800/599$, then $60$ divides $|G|$. Consequently, either $G\cong A_5$ or $G$ is solvable of order divisible by $60$.
\end{prop}
\begin{proof}
A cyclic subgroup $C$ of order $c$ has $\varphi(c)$ generators, all of order $c$. Hence $m(G)=\sum_C\varphi(|C|)/|C|$, summed over all cyclic subgroups $C$ of $G$. For $c\ge1$,
\[
 \frac{\varphi(c)}c=\prod_{r\mid c}\frac{r-1}r,
\]
where $r$ runs over the primes dividing $c$. Let $p$ be a prime. Only the factor for $r=p$ has a denominator divisible by $p$. It occurs only if $p\mid c$, and its $p$-adic valuation is $-1$. Hence $v_p(\varphi(c)/c)\ge-1$, and $v_p(\varphi(c)/c)\ge0$ if $p\nmid c$. Since $c=|C|$ divides $\exp G$, the ultrametric inequality gives $v_p(m(G))\ge-1$ for all $p$ and $v_p(m(G))\ge0$ for $p\nmid\exp G$. This is the first statement, because $p\mid\exp G$ if and only if $p\mid|G|$.
Now assume that $\hm(G)=1800/599$. Then $m(G)=599|G|/1800$, where $1800=2^3\cdot3^2\cdot5^2$ and $599$ is prime. Therefore
\[
 v_2(|G|)-3\ge-1,\qquad v_3(|G|)-2\ge-1,\qquad v_5(|G|)-2\ge-1,
\]
so $4$, $3$ and $5$ divide $|G|$. The last statement follows from Theorem~\ref{thm:main}.
\end{proof}

\begin{thm}\label{thm:60}
Let $G$ be a finite solvable group with $60\mid|G|$. Then $\hm(G)\ge40/13$, with equality if and only if $G\cong D_{60}$, the dihedral group of order $60$.
\end{thm}

Note that $D_{60}\cong C_2\times D_{30}$ and $40/13\approx3.077>1800/599\approx3.005$. The condition $60\mid|G|$ cannot be omitted, since $\hm(D_{30})=20/7\approx2.857$. Theorem~\ref{thm:60} follows from Theorem~\ref{thm:solv}.

\begin{cor}\label{cor:A5}
For a finite group $G$ we have $\hm(G)=1800/599$ if and only if $G\cong A_5$. In particular, $A_5$ is determined by the harmonic mean of its element orders among all finite groups.
\end{cor}

\begin{rem}\label{rem:data}
Using GAP 4.12.1 and SmallGrp 1.5.3, we computed $\hm(G)$ in exact arithmetic for all $16229$ solvable groups of order $60k\le1200$. The minimum is $40/13$, attained only by $D_{60}=\mathrm{SmallGroup}(60,12)$, and the next values are $16/5$ ($C_2^2\times D_{30}$) and $160/49$ ($C_2^3\times D_{30}$). For all $385$ nonsolvable groups of order at most $1500$, the two smallest values are $\hm(A_5)$ and $\hm(S_5)=600/179$. Among the nonsolvable groups $G\ne A_5$ of order at most $1500$ with $G/R(G)\cong A_5$, the smallest value is $\hm(C_2\times A_5)=1200/337$, attained only by $C_2\times A_5$. No proof uses these computations.
\end{rem}

Proposition~\ref{prop:nilp} and Example~\ref{ex:dih} below are special cases of Theorem~\ref{thm:solv} and are not used later. We include them because they give a short proof of Theorem~\ref{thm:60} for a special class of groups and explain the constant $40/13$.

\begin{lem}\label{lem:pgroup}
Let $P$ be a nontrivial $p$-group. Then $m(P)/|P|\le(2p-1)/p^2$, with equality if and only if $|P|=p$.
\end{lem}
\begin{proof}
All non-identity elements have order at least $p$, so $m(P)\le1+(|P|-1)/p$, that is,
\[
 \frac{m(P)}{|P|}\le\frac1p+\Big(1-\frac1p\Big)\frac1{|P|}.
\]
The right-hand side is strictly decreasing in $|P|$. For $|P|=p$ it equals $\frac1p+\frac{p-1}{p^2}=\frac{2p-1}{p^2}$, and this value is attained, since then all non-identity elements have order $p$. For $|P|\ge p^2$ the bound is strictly smaller.
\end{proof}

For finite groups $A$ and $B$ of coprime orders we have $o(a,b)=o(a)o(b)$, hence $m(A\times B)=m(A)m(B)$. In particular, $m$ is multiplicative over the Sylow subgroups of a nilpotent group.

\begin{prop}\label{prop:nilp}
Let $G$ be a finite group with $60\mid|G|$ that has a nilpotent subgroup $H$ of index $2$. Then $\hm(G)\ge40/13$, with equality if and only if $G\cong D_{60}$.
\end{prop}
\begin{proof}
The subgroup $H$ is normal, and $|H|=|G|/2$ is divisible by $2$, $3$ and $5$. Write $H=H_2\times K$, where $H_2$ is the Sylow $2$-subgroup and $K$ the Hall $2'$-subgroup of $H$. By Lemma~\ref{lem:pgroup}, $m(H_2)/|H_2|\le3/4$. The group $K$ is the direct product of its Sylow subgroups, and those for $p=3$ and $p=5$ are nontrivial. Using $m(K_p)/|K_p|\le(2p-1)/p^2<1$ for every nontrivial Sylow subgroup $K_p$, we obtain
\[
 \frac{m(K)}{|K|}=\prod_p\frac{m(K_p)}{|K_p|}\le\frac59\cdot\frac9{25}=\frac15.
\]
Hence $m(H)=m(H_2)m(K)\le\frac3{20}|H|$. Every element of $G\setminus H$ has even order, since its image in $G/H\cong C_2$ is nontrivial, so it contributes at most $1/2$. Therefore
\[
 m(G)\le\frac3{20}|H|+\frac12|H|=\frac{13}{20}|H|=\frac{13}{40}|G|,
\]
and $\hm(G)\ge40/13$.
Now assume that equality holds. Then $m(H_2)/|H_2|=3/4$, so $|H_2|=2$ by Lemma~\ref{lem:pgroup}. Equality in the estimate for $K$ gives $|K_3|=3$, $|K_5|=5$ and $K_p=\triv$ for $p\ge7$, so $K\cong C_{15}$ and $H\cong C_{30}$. Moreover every element of $G\setminus H$ is an involution. Let $x\in G\setminus H$. For $h\in H$ the element $xh$ is an involution, so $xhx^{-1}=h^{-1}$. Hence $x$ inverts $H$ and $G=H\rtimes\langle x\rangle\cong D_{60}$. Conversely, $m(D_{60})=m(C_{30})+15=\frac32\cdot3+15=\frac{39}2$, so $\hm(D_{60})=60\cdot\frac2{39}=\frac{40}{13}$.
\end{proof}

\begin{exa}\label{ex:dih}
Let $A$ be a finite abelian group of odd order with $15\mid|A|$. Counting elements gives $m(\Dih(A))=m(A)+|A|/2$. In $C_2\times\Dih(A)=\langle z\rangle\times\Dih(A)$, the elements $(z,a)$ with $a\in A$ have order $2o(a)$ because $|A|$ is odd, and the elements outside $\langle z\rangle\times A$ are involutions. Therefore
\[
 m\big(C_2\times\Dih(A)\big)=\frac32m(A)+|A|,\qquad \hm\big(C_2\times\Dih(A)\big)=\frac4{1+\frac32m(A)/|A|}\ge\frac{40}{13},
\]
with equality if and only if $A\cong C_{15}$. This is the special case $H=C_2\times A$ of Proposition~\ref{prop:nilp}, and $C_2\times\Dih(C_{15})\cong D_{60}$.
\end{exa}

\section{\bf Proof of Theorem~\ref{thm:60}}\label{sec:solv}

In this section we prove Theorem~\ref{thm:60} and Corollary~\ref{cor:A5}. We follow the strategy of \cite[Section 4]{HB}, which considers a chief series of $G$ and the mean value of $1/o(y)$ on the cosets of an elementary abelian normal subgroup. The exact formula for this mean value (Lemma~\ref{lem:mean}, based on Lemma~\ref{lem:defect}), the determination of the quotient of least order divisible by $5$ (Lemma~\ref{lem:five}, including the Brauer character argument) and the analysis of the extremal groups in Lemmas~\ref{lem:D30} and~\ref{lem:D30ext} give sharper estimates and the sharp constant $40/13$. We obtain the following theorem, which strengthens \cite[Proposition 4.3]{HB} (there $\hm(G)\ge100/33$ for $G\not\cong D_{30}$).

\begin{thm}\label{thm:solv}
Let $G$ be a finite solvable group with $15\mid|G|$ and $\hm(G)\le40/13$. Then $G\cong D_{30}$ or $G\cong D_{60}$.
\end{thm}

For a finite subset $S$ of a group let
\[
 \mu(S)=\frac1{|S|}\sum_{y\in S}\frac1{o(y)}
\]
be the mean value of $1/o(y)$ on $S$. Then $\mu(G)=m(G)/|G|=1/\hm(G)$, and $\hm(G)\le40/13$ if and only if $\mu(G)\ge13/40$. For $N\trianglelefteq G$ we have $\mu(G)=|G/N|^{-1}\sum_{gN\in G/N}\mu(gN)$, and $\mu(gN)\le1/o(gN)$ by \eqref{eq:coset}. If $X=V\rtimes H$ with $V\trianglelefteq X$ and $h\in H$, we write $\mu(h)=\mu(Vh)$.

\begin{lem}\label{lem:mean}
Let $V\trianglelefteq Y$ be an elementary abelian $p$-group, and let $gV\in Y/V$ have order $e$ with $p\nmid e$. Let $g'\in gV$ be an element of order $e$ (see Lemma~\ref{lem:defect}) and $d=\dim_{\mathbb F_p}C_V(g')$. Then
\[
 \mu(gV)=\frac1e\Big(\frac1p+\Big(1-\frac1p\Big)p^{-d}\Big).
\]
In particular $\mu(gV)=\mu(V)/e$ if $g'$ centralizes $V$, $\mu(gV)=1/e$ if $C_V(g')=\triv$, and $\mu(gV)\le(2p-1)/(ep^2)$ if $C_V(g')\ne\triv$.
\end{lem}
\begin{proof}
By Lemma~\ref{lem:defect}, $\sum_{y\in gV}\big(\frac1e-\frac1{o(y)}\big)=\delta(gV)=\big(|V|-|V|/|C_V(g')|\big)\frac1e\big(1-\frac1p\big)$. Dividing by $|V|$ gives $\frac1e-\mu(gV)=\frac1e(1-p^{-d})(1-\frac1p)$, which yields the formula. For $V$ of order $p^d$ we have $\mu(V)=\frac1p+(1-\frac1p)p^{-d}$, which gives the second statement. If $d\ge1$, the expression is at most $\frac1e\big(\frac1p+\frac{p-1}{p^2}\big)=\frac{2p-1}{ep^2}$.
\end{proof}

\begin{lem}\label{lem:mu}
\begin{enumerate}
\item[(a)] If $N\ne\triv$, then $\mu(N)\le\frac12+\frac1{2|N|}$.
\item[(b)] If $P$ is a nontrivial $p$-group, then $\mu(P)\le\frac1p+\big(1-\frac1p\big)\frac1{|P|}$. In particular $\mu(P)\le(2p-1)/p^2\le13/49$ if $p\ge7$. For $p=2$, $3$ and $5$, the value $\mu(P)$ is at most $3/4$, $5/9$ and $9/25$, respectively, and at most $5/8$, $11/27$ and $29/125$, respectively, if $|P|\ge p^2$.
\item[(c)] If $A$ and $B$ have coprime orders, then $\mu(A\times B)=\mu(A)\mu(B)$. In particular, for an abelian group $A$ the value $\mu(A)$ is the product of the values $\mu(A_q)$ over the Sylow subgroups $A_q$ of $A$.
\item[(d)] If $N\trianglelefteq G$, then $\mu(G)\le\mu(G/N)-(1-\mu(N))/[G:N]$. In particular $\mu(G)<\mu(G/N)$ if $N\ne\triv$.
\item[(e)] $\mu(C_5)=\frac9{25}$, $\mu(C_{10})=\frac{27}{100}$, $\mu(D_{10})=\frac{43}{100}$, $\mu(C_5\rtimes C_4)=\frac{17}{50}$ (Frobenius group of order $20$), $\mu(C_{15})=\frac15$, $\mu(D_{30})=\frac7{20}$ and $\mu(D_{60})=\frac{13}{40}$.
\end{enumerate}
\end{lem}
\begin{proof}
(a) All non-identity elements have order at least $2$. (b) This is the first inequality in the proof of Lemma~\ref{lem:pgroup}, and the listed values follow by inserting $p$ and $|P|$. (c) This follows from $m(A\times B)=m(A)m(B)$. (d) By \eqref{eq:defect} and $\delta(X)\ge0$, we have $m(G)\le|N|\,m(G/N)-\delta(N)=|N|\,m(G/N)-(|N|-m(N))$. Dividing by $|G|$ gives the inequality, and $\mu(N)<1$ for $N\ne\triv$. (e) For $C_5\rtimes C_4$ we have $m=1+\frac45+\frac52+\frac{10}4=\frac{34}5$. For $D_{10}$, $m=1+\frac45+\frac52=\frac{43}{10}$. For $C_{10}$, $m=\frac32\cdot\frac95=\frac{27}{10}$. For $D_{30}$, $m=m(C_{15})+\frac{15}2=\frac{21}2$, and $m(D_{60})=\frac{39}2$ was computed in the proof of Proposition~\ref{prop:nilp}.
\end{proof}

We first determine the quotient of least order divisible by $5$.

\begin{lem}\label{lem:five}
Let $G$ be a finite solvable group with $5\mid|G|$ and $\mu(G)\ge13/40$. Let $Q$ be a quotient of $G$ of least order divisible by $5$. Then $Q\cong C_5$, $Q\cong D_{10}$ or $Q\cong C_5\rtimes C_4$.
\end{lem}
\begin{proof}
Let $V$ be a minimal normal subgroup of $Q$. By minimality of $Q$, $5\nmid|Q/V|$. Since $V$ is elementary abelian, it is a $5$-group, say $|V|=5^d$. As $\gcd(|V|,|Q/V|)=1$, the Schur--Zassenhaus theorem gives $Q=V\rtimes H$ with $H\cong Q/V$ and $5\nmid|H|$. Let $\rho$ be the homomorphism $H\to\mathrm{GL}_d(5)$ given by conjugation. Since $V$ is minimal normal, $\rho$ is irreducible. The kernel $\ker\rho=C_H(V)$ is normal in $Q$ and meets $V$ trivially. Hence $5$ divides $|Q/\ker\rho|$, and since $Q/\ker\rho$ is a quotient of $G$ of order at most $|Q|$, minimality of $Q$ gives $\ker\rho=\triv$. By Lemma~\ref{lem:mu}(d), $\mu(Q)\ge\mu(G)\ge13/40$.

If $d=1$, then $H$ embeds in $\mathrm{GL}_1(5)\cong C_4$, so $H\in\{\triv,C_2,C_4\}$ and $Q\in\{C_5,D_{10},C_5\rtimes C_4\}$.
Now let $d\ge2$. We show that $\mu(Q)<13/40$, a contradiction. By Lemma~\ref{lem:mu}(b), $\mu(V)\le29/125<1/4$. For $h\in H$, Lemma~\ref{lem:mean} with $g'=h$ gives $\mu(h)=\mu(Vh)$.

(i) Suppose that $-I\in\rho(H)$, say $\rho(z)=-I$. Since $\rho$ is faithful, $z$ is a central involution of $H$. Moreover $|H|\ge4$, since for $H=\{1,z\}$ the group $H$ acts by scalars and every line of $V$ is invariant, contradicting irreducibility for $d\ge2$. We split $H$ into the pairs $\{h,zh\}$. For $\{1,z\}$ we have $\mu(1)+\mu(z)=\mu(V)+\frac12$, since every element of $Vz$ is an involution. For all other pairs we show that $\mu(h)+\mu(zh)\le\frac12$.
\begin{itemize}
\item If $h$ or $zh$ has odd order $e\ge3$, say $h$ (the other case is symmetric, as $h=z\cdot zh$), then $o(zh)=2e$ and $\mu(h)+\mu(zh)\le\frac1e+\frac1{2e}\le\frac12$.
\item If $h$ is an involution different from $z$, then so is $zh$. Both $\rho(h)$ and $\rho(zh)=-\rho(h)$ are involutions different from $-I$, hence have a nonzero fixed vector, and $\mu(h),\mu(zh)\le\frac9{50}$ by Lemma~\ref{lem:mean}. Thus $\mu(h)+\mu(zh)\le\frac9{25}<\frac12$.
\item In all other cases neither $h$ nor $zh$ has odd order and the pair is not $\{1,z\}$. If one of them is an involution, so is the other, since $h=z\cdot zh$ is a product of commuting elements of order at most $2$, and this case was treated above. Otherwise both have even order at least $4$ and $\mu(h)+\mu(zh)\le\frac12$.
\end{itemize}
Therefore $\mu(Q)\le\frac1{|H|}\big(\mu(V)+\frac12+(\frac{|H|}2-1)\frac12\big)=\frac14+\frac{\mu(V)}{|H|}\le\frac14+\frac{29}{500}<\frac{13}{40}$.

(ii) Suppose that $-I\notin\rho(H)$. Then $\mu(1)=\mu(V)<\frac14$. If $o(h)=2$, then $\rho(h)\ne-I$ has a nonzero fixed vector and $\mu(h)\le\frac9{50}$. If $o(h)=3$, then $\mu(h)\le\frac3{25}$ when $C_V(h)\ne\triv$ and $\mu(h)=\frac13$ when $C_V(h)=\triv$. If $o(h)\ge4$, then $\mu(h)\le\frac14$. Let $\lambda$ be the proportion of elements $h\in H$ with $o(h)=3$ and $C_V(h)=\triv$. Then $\mu(Q)\le\frac\lambda3+\frac{1-\lambda}4$.
Since $5\nmid|H|$, the Brauer character $\varphi$ of the $\mathbb F_5H$-module $V$ is a class function on $H$. Its value $\varphi(h)$ is the sum of the complex lifts (roots of unity) of the eigenvalues of $\rho(h)$, and
\[
 \frac1{|H|}\sum_{h\in H}\varphi(h)=\dim V^H
\]
(cf.\ \cite[Chapter 15]{Isaacs}, or lift $V$ to a module over the $5$-adic integers with character $\varphi$). Here $\varphi(1)=d$ and $\dim V^H=0$, since $V$ is irreducible of dimension $d\ge2$. Hence $\sum_{h\in H}\varphi(h)=0$. If $o(h)=3$ and $C_V(h)=\triv$, all eigenvalues of $\rho(h)$ are primitive cube roots of unity, so $\operatorname{Re}\varphi(h)=-d/2$. For all other $h$, $\operatorname{Re}\varphi(h)\le d$. Therefore $0\le-\lambda\frac d2+(1-\lambda)d$, so $\lambda\le\frac23$ and $\mu(Q)\le\frac29+\frac1{12}=\frac{11}{36}<\frac{13}{40}$.
\end{proof}

\begin{lem}\label{lem:D10}
Let $G$ be a finite solvable group with $15\mid|G|$ and $\mu(G)\ge13/40$. Then $G$ has a quotient isomorphic to $D_{10}$.
\end{lem}
\begin{proof}
Let $Q=G/N$ be as in Lemma~\ref{lem:five}. Since $3\nmid|Q|$, $3$ divides $|N|$, so $N\ne\triv$ and $\mu(N)\le\frac12+\frac16=\frac23$ by Lemma~\ref{lem:mu}(a). If $Q\cong C_5$, then Lemma~\ref{lem:mu}(d),(e) give $\mu(G)\le\frac9{25}-\frac1{3\cdot5}<\frac{13}{40}$. If $Q\cong C_5\rtimes C_4$, then $\mu(G)\le\frac{17}{50}-\frac1{3\cdot20}=\frac{97}{300}<\frac{13}{40}$. Both contradict $\mu(G)\ge13/40$, so $Q\cong D_{10}$.
\end{proof}

\begin{lem}\label{lem:D30}
Let $G$ be a finite solvable group with $15\mid|G|$ and $\mu(G)\ge13/40$. Then $G$ has a normal subgroup $N$ such that $G/N\cong D_{30}$ or $G/N\cong D_{60}$. Moreover $N$ can be chosen as a member of a chief series of $G$.
\end{lem}
\begin{proof}
By Lemma~\ref{lem:D10} there is $L\trianglelefteq G$ with $G/L\cong D_{10}$. Choose a segment $\triv=N_0<N_1<\dots<N_s=L$ of a chief series of $G$ through $L$. Since $3\mid|G|$ and $3\nmid|G/L|$, there is a largest $i<s$ with $3\mid|G/N_i|$. Put $X=G/N_i$, $H=G/N_{i+1}$ and $V=N_{i+1}/N_i$. Then $V$ is a minimal normal subgroup of $X$, hence an elementary abelian $p$-group. Since $3\nmid|H|$ and $3\mid|X|$, $V$ is a $3$-group, and $X=V\rtimes H$ by the Schur--Zassenhaus theorem. Let $\pi$ denote the surjection $H\to G/L\cong D_{10}$. By Lemma~\ref{lem:mu}(d), $\mu(X)\ge\mu(G)\ge13/40$. We show that $X\cong D_{30}$ or $X\cong D_{60}$.

Let $\rho$ be the homomorphism $H\to\mathrm{GL}(V)$ given by conjugation, let $K=\ker\rho$, and let $\mu(h)=\mu(Vh)$ for $h\in H$. Note that $3\nmid o(h)$ for all $h\in H$, and $\mu(V)\le5/9$ by Lemma~\ref{lem:mu}(b). We have $\mu(h)\le1/o(h)$, and we use the following facts.
\begin{itemize}
\item If $5\mid o(h)$, then $\mu(h)\le\frac15$.
\item If $h$ is an involution with $\rho(h)=-I$, then $(vh)^2=1$ for all $v\in V$, so $\mu(h)=\frac12$.
\item If $h$ is an involution with $\rho(h)\ne-I$, then, writing $V$ additively, $vh$ is an involution if $(I+\rho(h))v=0$ and has order $6$ otherwise. The kernel of $I+\rho(h)\ne0$ has index at least $3$ in $V$, so the proportion $s$ of such $v$ satisfies $s\le\frac13$ and $\mu(h)\le\frac s2+\frac{1-s}6\le\frac5{18}$.
\item If $o(h)\ge4$, then $\mu(h)\le\frac14$.
\end{itemize}

\emph{Case (a), $\rho(H)\ne\{I,-I\}$.} Let $\Omega=\pi^{-1}(\{\text{the four nontrivial rotations of }D_{10}\})$. Then $|\Omega|=\frac25|H|$ and $\mu(h)\le\frac15$ on $\Omega$. Let $B$ be the set of involutions $h\in H$ with $\rho(h)=-I$, and $b=|B|/|H|$. Then $B\cap\Omega=\emptyset$. Every other $h\ne1$ satisfies $\mu(h)\le\frac5{18}$, and $\mu(1)=\mu(V)\le\frac59$. Hence
\[
 \mu(X)\le\frac1{|H|}\cdot\frac59+\frac25\cdot\frac15+\frac b2+\Big(\frac35-b-\frac1{|H|}\Big)\frac5{18}=\frac{37}{150}+\frac29b+\frac5{18|H|}.
\]
Since $10\mid|H|$, the last term is at most $\frac1{36}$. If $B\ne\emptyset$, then $-I\in\rho(H)$ and $B$ lies in a coset of $K$, so $b\le|K|/|H|=1/|\rho(H)|$, where $|\rho(H)|$ is even and at least $4$. If $|\rho(H)|=4$, then $4\mid|H|$ and $10\mid|H|$, so $|H|\ge20$ and $\mu(X)\le\frac{37}{150}+\frac1{18}+\frac1{72}<0.3162$. If $|\rho(H)|\ge6$, then $b\le\frac16$ and $\mu(X)\le\frac{37}{150}+\frac1{27}+\frac1{36}<0.3115$. If $B=\emptyset$, then $\mu(X)\le\frac{37}{150}+\frac1{36}<0.275$. In all cases $\mu(X)<\frac{13}{40}$, a contradiction.

\emph{Case (b), $\rho(H)=\{I,-I\}$.} Then $[H:K]=2$, every $h\in H\setminus K$ has even order and satisfies $\mu(h)\le\frac12$, and Lemma~\ref{lem:mean} gives $\mu(h)=\mu(V)/o(h)$ for $h\in K$. Hence
\begin{equation}\label{eq:caseb}
 \mu(X)\le\frac12\mu(V)\mu(K)+\frac14\le\frac14+\frac5{18}\mu(K).
\end{equation}
Since $H/K\cong C_2$ maps onto $D_{10}/\pi(K)$, either $\pi(K)=D_{10}$ or $\pi(K)\cong C_5$.

If $\pi(K)=D_{10}$, then $\mu(K)\le\mu(D_{10})=\frac{43}{100}$ by Lemma~\ref{lem:mu}(d). The restriction of $\pi$ to $H\setminus K$ maps onto $D_{10}$ with fibres of equal size, because $H\setminus K$ is a single coset $h_0K$, $\pi(K)=D_{10}$, and every nonempty fibre of $\pi|_{h_0K}$ is a coset of $\ker\pi\cap K$. If $\pi(h)$ is a nontrivial rotation for $h\in H\setminus K$, then $10\mid o(h)$ and $\mu(h)\le\frac1{10}$, and $4$ of the $10$ fibres are of this kind. Hence the mean of $\mu$ over $H\setminus K$ is at most $\frac1{10}(6\cdot\frac12+4\cdot\frac1{10})=\frac{17}{50}$, and $\mu(X)\le\frac12\cdot\frac{17}{50}+\frac12\cdot\frac59\cdot\frac{43}{100}<0.2895<\frac{13}{40}$, a contradiction.

Now let $\pi(K)\cong C_5$ and $W=\ker(\pi|_K)$. Then $K/W\cong C_5$ and $3\nmid|W|$.

\emph{Subcase $|W|=1$.} Then $K\cong C_5$, $|H|=10$ and $\pi$ is an isomorphism, so $H\cong D_{10}$. Every $\tau\in H\setminus K$ is an involution with $\rho(\tau)=-I$, so $\mu(\tau)=\frac12$ and $\mu(X)=\frac14+\frac12\mu(V)\cdot\frac9{25}$. If $|V|\ge9$, then $\mu(V)\le\frac{11}{27}$ and $\mu(X)\le\frac14+\frac{11}{150}=\frac{97}{300}<\frac{13}{40}$, a contradiction. If $|V|=3$, then $VK=V\times K\cong C_{15}$ is inverted by $\tau$ and $X\cong D_{30}$.

\emph{Subcase $|W|=2$.} Then $W$ is central in $K$ and $K/W$ is cyclic, so $K$ is abelian, $K\cong C_{10}$, $\mu(K)=\frac{27}{100}$, and \eqref{eq:caseb} gives $\mu(X)\le\frac14+\frac5{18}\cdot\frac{27}{100}=\frac{13}{40}$. Since $\mu(X)\ge\frac{13}{40}$, equality holds. Hence $\mu(V)=\frac59$, so $|V|=3$, and $\mu(h)=\frac12$ for all $h\in H\setminus K$, so every element of $H\setminus K$ is an involution. For $\tau\in H\setminus K$ and $k\in K$ the element $\tau k$ is an involution, so $\tau k\tau^{-1}=k^{-1}$. Thus $H=K\rtimes\langle\tau\rangle\cong D_{20}$, $\rho(\tau)=-I$, and $X=(V\times K)\rtimes\langle\tau\rangle$, where $V\times K\cong C_{30}$ is inverted by $\tau$. Hence $X\cong D_{60}$.

\emph{Subcase $|W|\ge4$.} The elements of $K$ outside $W$ have order divisible by $5$, so $\mu(K)\le\frac15(\mu(W)+\frac45)$. If $\mu(W)<\frac{11}{20}$, then $\mu(K)<\frac{27}{100}$. If $\mu(W)\ge\frac{11}{20}$, then Lemma~\ref{lem:mu}(a) gives $|W|\le10$, so $|W|\in\{4,5,7,8,10\}$ since $3\nmid|W|$. The groups of these orders have the following values of $\mu(W)$.
\begin{center}
\begin{tabular}{lcccccccccc}
\toprule
$W$ & $C_4$ & $C_2^2$ & $C_5$ & $C_7$ & $C_8$ & $C_4\times C_2$ & $D_8$ & $Q_8$ & $C_2^3$ & $C_{10}$, $D_{10}$\\
\midrule
$\mu(W)$ & $\frac12$ & $\frac58$ & $\frac9{25}$ & $\frac{13}{49}$ & $\frac5{16}$ & $\frac7{16}$ & $\frac12$ & $\frac38$ & $\frac9{16}$ & $\frac{27}{100}$, $\frac{43}{100}$\\
\bottomrule
\end{tabular}
\end{center}
Thus $\mu(W)\ge\frac{11}{20}$ only for $W\cong C_2^2$ ($\mu=\frac58$) and $W\cong C_2^3$ ($\mu=\frac9{16}$). In both cases $C_5$ acts trivially on $W$, since $5\nmid|\mathrm{GL}_2(2)|,|\mathrm{GL}_3(2)|$, so $K=W\times C_5$ and $\mu(K)=\mu(W)\cdot\frac9{25}<\frac{27}{100}$. In all cases $\mu(K)<\frac{27}{100}$, and \eqref{eq:caseb} gives $\mu(X)<\frac{13}{40}$, a contradiction.

Cases (a) and (b) exhaust all possibilities, so $X\cong D_{30}$ or $X\cong D_{60}$. Since $X=G/N_i$ and $N_i$ lies in the chosen segment, which refines to a chief series of $G$, the subgroup $N=N_i$ has the additional property stated in the lemma.
\end{proof}

\begin{lem}\label{lem:D30ext}
Let $Y$ be a finite group with a nontrivial elementary abelian normal $p$-subgroup $V$ such that $Y/V\cong D_{30}$. Then $\mu(Y)\le\frac{13}{40}$, with equality if and only if $Y\cong D_{60}$.
\end{lem}
\begin{proof}
Let $Q=Y/V=\langle a,\tau\rangle$ with $o(a)=15$, $o(\tau)=2$ and $\tau a\tau^{-1}=a^{-1}$. We call the elements of $\langle a\rangle$ \emph{rotations} and the other elements \emph{reflections}. The group $Q$ is generated by its reflections, and any two reflections are conjugate in $Q$. Let $\rho$ be the homomorphism $Q\to\mathrm{GL}(V)$ given by conjugation. For a rotation $h$ we have $\mu(h)\le1/o(h)$, so the rotations contribute at most $\frac1{30}m(C_{15})=\frac1{10}$ to $\mu(Y)$. For a reflection $r$ we have $\mu(r)\le\frac12$.

\emph{Case $p=2$, with some (hence every) reflection acting nontrivially.} Let $x\in Y$ lie over a reflection $r$. Then $x^2\in V$, and $(vx)^2=1$ if and only if $(I+\rho(r))v=x^2$. This equation either has no solution or its solutions form a coset of $\ker(I+\rho(r))$, which is a proper subspace. So at most half of the elements of $Vx$ are involutions, and the others have order $4$. Thus $\mu(r)\le\frac12\cdot\frac12+\frac12\cdot\frac14=\frac38$ and $\mu(Y)\le\frac12\cdot\frac38+\frac1{10}=\frac{23}{80}<\frac{13}{40}$.

\emph{Case $p=2$, with every reflection acting trivially.} Then $\rho$ is trivial, $V$ is central, and Lemma~\ref{lem:mean} gives $\mu(h)=\mu(V)/o(h)$ for every rotation $h$, since $o(h)$ is odd. Hence
\[
 \mu(Y)\le\frac14+\frac{\mu(V)}{10}\le\frac14+\frac3{40}=\frac{13}{40},
\]
using $\mu(V)\le\frac34$. Equality holds if and only if $|V|=2$ and $\mu(r)=\frac12$ for every reflection $r$, that is, all elements over reflections are involutions. Then the preimage $A$ of $\langle a\rangle$ has order $30$, $V$ is central in $A$ and $A/V$ is cyclic, so $A$ is abelian and $A=V\times C$ with $C\cong C_{15}$. A lift $x$ of $\tau$ is an involution that inverts $C$ (since $C\cong A/V$ and $\tau$ inverts $\langle a\rangle$) and centralizes $V$. Thus $Y=(C\rtimes\langle x\rangle)\times V\cong D_{30}\times C_2\cong D_{60}$.

\emph{Case $p$ odd, with some (hence every) reflection not acting as $-I$.} For a reflection $r$ we have $\rho(r)^2=I$ and $\rho(r)\ne-I$, so $C_V(r)\ne\triv$. By Lemma~\ref{lem:mean}, $\mu(r)\le\frac12\cdot\frac{2p-1}{p^2}\le\frac5{18}$, and $\mu(Y)\le\frac12\cdot\frac5{18}+\frac1{10}<\frac{13}{40}$.

\emph{Case $p$ odd, with every reflection acting as $-I$.} Then every rotation, being a product of two reflections, acts trivially. Let $A$ be the preimage of $\langle a\rangle$. Then $V$ is central in $A$ and $A/V$ is cyclic, so $A$ is abelian of order $15|V|$. The elements outside $A$ lie over reflections and contribute at most $\frac14$, so $\mu(Y)\le\frac14+\frac12\mu(A)$. By Lemma~\ref{lem:mu}(c), $\mu(A)=\prod_q\mu(A_q)$ over the Sylow subgroups $A_q$ of $A$. If $p\ge7$, then $\mu(A)\le\frac59\cdot\frac9{25}\cdot\frac{13}{49}<0.06$, so $\mu(Y)<\frac{13}{40}$. If $p=3$, then $|A_3|=3|V|\ge9$, so $\mu(A)\le\frac{11}{27}\cdot\frac9{25}=\frac{11}{75}$ and $\mu(Y)\le\frac14+\frac{11}{150}=\frac{97}{300}<\frac{13}{40}$. If $p=5$, then $|A_5|=5|V|\ge25$, so $\mu(A)\le\frac59\cdot\frac{29}{125}=\frac{29}{225}$ and $\mu(Y)\le\frac14+\frac{29}{450}<\frac{13}{40}$.

Conversely, $\mu(D_{60})=\frac{13}{40}$ by Lemma~\ref{lem:mu}(e).
\end{proof}

\begin{proof}[Proof of Theorem~\ref{thm:solv}]
Let $G$ be solvable with $15\mid|G|$ and $\mu(G)\ge13/40$. By Lemma~\ref{lem:D30} there is a normal subgroup $N_i$ of $G$ that belongs to a chief series $\triv=N_0<N_1<\dots<N_s$ of $G$ and satisfies $X=G/N_i\cong D_{30}$ or $D_{60}$. By Lemma~\ref{lem:mu}(d), $\mu(G)\le\mu(X)$, with strict inequality if $N_i\ne\triv$.
If $X\cong D_{60}$, then $\mu(X)=\frac{13}{40}\le\mu(G)$, so $N_i=\triv$ and $G\cong D_{60}$.
Let $X\cong D_{30}$. If $i=0$, then $G\cong D_{30}$. If $i>0$, let $Y=G/N_{i-1}$. Then $V=N_i/N_{i-1}$ is a nontrivial elementary abelian normal subgroup of $Y$ with $Y/V\cong D_{30}$, and $\mu(Y)\ge\mu(G)\ge\frac{13}{40}$. By Lemma~\ref{lem:D30ext}, $Y\cong D_{60}$ and $\mu(Y)=\frac{13}{40}$. As above, $N_{i-1}=\triv$, so $G\cong D_{60}$.
\end{proof}

\begin{proof}[Proof of Theorem~\ref{thm:60}]
Let $G$ be solvable with $60\mid|G|$ and $\hm(G)\le40/13$. Then $15\mid|G|$, so $G\cong D_{30}$ or $G\cong D_{60}$ by Theorem~\ref{thm:solv}. Since $60\nmid|D_{30}|$, we have $G\cong D_{60}$. Conversely, $\hm(D_{60})=40/13$. Hence $\hm(G)>40/13$ for all other solvable groups $G$ with $60\mid|G|$.
\end{proof}

\begin{proof}[Proof of Corollary~\ref{cor:A5}]
Let $\hm(G)=1800/599$. If $G$ is nonsolvable, then $G\cong A_5$ by Theorem~\ref{thm:main}. If $G$ is solvable, then $60\mid|G|$ by Proposition~\ref{prop:60}, and $\hm(G)=1800/599<40/13$ contradicts Theorem~\ref{thm:60}. Conversely, $\hm(A_5)=1800/599$.
\end{proof}

\begin{rem}\label{rem:sharp}
Theorem~\ref{thm:solv} is sharp, since $\hm(D_{30})=20/7$ and $\hm(D_{60})=40/13$. Hence every solvable group $G\notin\{D_{30},D_{60}\}$ with $15\mid|G|$ satisfies $\hm(G)>40/13$. The proof in this section does not use CFSG.
\end{rem}

%------------------------------------------------------------------------------------%

{\bf Acknowledgments:} The author thanks Sultan Qaboos University for its support.

\adresa{Department of Mathematics, College of Science, Sultan Qaboos University, \\ P.O. Box 36, Al Khod 123, Sultanate of Oman \\
E-mail: {\tt k.mehmood@squ.edu.om}
}
\end{document}